\documentclass[12pt]{amsart}

\usepackage{geometry}
\usepackage{eucal}
\usepackage{mathdots,mathtools}
\usepackage{mleftright}
\usepackage[scr=boondox]{mathalpha}
\usepackage{tikz-cd}
\usepackage{float}
\usepackage{braket}
\usepackage{verbatim}
\usepackage{hyperref}

\theoremstyle{plain}
\newtheorem{lem}{Lemma}[section]
\newtheorem{corl}[lem]{Corollary}
\newtheorem{thml}[lem]{Theorem}

\newtheorem{prpl}[lem]{Proposition}
\newtheorem{rmkl}[lem]{Remark}

\numberwithin{equation}{section}

\newcommand{\Gal}{{\operatorname{Gal}}}
\newcommand{\Norm}{\operatorname{Norm}}
\newcommand{\BC}{{\mathbb {C}}}
\newcommand{\Tr}{\operatorname{Tr}}
\newcommand{\GL}{{\mathrm{GL}}}
\newcommand{\Ind}{{\mathrm{Ind}}}
\newcommand{\CW}{{\mathcal{W}}}
\newcommand{\CS}{{\mathcal{S}}}
\newcommand{\trans}{{ \, {}^\mathsf{T} }}
\newcommand{\CF}{{\mathcal {F}}}
\newcommand{\oZ}{\operatorname{Z}}
\newcommand{\od}{\operatorname{d}}
\newcommand{\oL}{\operatorname{L}}
\newcommand{\As}{\mathrm{As}}
\newcommand{\CX}{{\mathcal {X}}}
\newcommand{\CB}{{\mathcal {B}}}
\newcommand{\CT}{{\mathcal {T}}}
\newcommand{\diag}{\operatorname{diag}}
\newcommand{\BQ}{{\mathbb {Q}}}
\newcommand{\BR}{{\mathbb {R}}}
\newcommand{\BZ}{{\mathbb {Z}}}
\newcommand{\rank}{{\mathrm{rank}}}
\newcommand{\tr}{{\mathrm{tr}}}

\begin{document}

\title[Flicker-Asai periods]{On the Flicker-Asai periods for principal series representations}

\author[X. Wang]{Xinrui Wang}
\address{School of Mathematical Sciences, Zhejiang University, Hangzhou, Zhejiang, P. R. China}
\email{12435014@zju.edu.cn}

\begin{abstract}
    For principal series representations of $  \GL_n(E) $, where $ E / F $ is a quadratic extension of local fields of characteristic zero, we study the relation between the Flicker-Asai integral and an integral over the open orbit of $ \GL_n(F) $ acting on a certain variety. We determine the explicit modifying factors relating these integrals and establish a functional equation for the open-orbit integral. Our treatment is uniform for all local fields of characteristic zero and is based on an inductive argument using Godement sections. 
\end{abstract}

\maketitle
\tableofcontents

\section{Introduction and the main results}

The Asai L-function was introduced by Asai \cite{A77}. Flicker \cite{FL88,FL93} developed its Rankin-Selberg theory and introduced the corresponding local zeta integrals. Related local results were obtained independently by Kable \cite{K04}. Beuzart-Plessis \cite{BP21} subsequently established the local functional equation in the Archimedean case and proved the compatibility between Rankin-Selberg and Artin $\varepsilon$-factors over local fields of characteristic zero.

In this paper, we consider another integral arising from a certain open orbit in a suitable variety. The comparison between these two integrals is the central theme of our work. To carry out this comparison, we use the theory of Godement sections and an inductive argument.

\subsection{Flicker-Asai integrals}

Assume that $ E / F $ is a quadratic extension of local fields of characteristic zero,  with Galois involution  $ \sigma\in \Gal( E / F ) $. Denote by $ | \cdot |_E $ and $ | \cdot |_F $  the normalized absolute values on $E$ and $F$ respectively, so that 
\[
    |x|_E = \mleft| \Norm^E_F (x) \mright|_F = | x \sigma(x) |_F, \qquad x \in E.
\]
Denote by $ | \cdot | $ the usual modulus of complex numbers, which should not be confused with the absolute value $ | \cdot |_\BC $. Fix an element $ \tau \in E^\times $ such that $ \sigma( \tau ) = -\tau $. Let $ \psi' $ be a nontrivial unitary additive character of $F$, and define an additive character 
$ \psi(x): = \psi' ( \Tr^E_F( \tau x ) ) $ of $E$ so that $ \psi $ is trivial on $F$.

For a positive integer $n$, write $ G_n: = \GL_n(E) $. The involution $ \sigma $ acts entrywise on matrices over $E$. For any $ \sigma $-stable subgroup $ H $ of $ G_n $, denote by $ H^\sigma $ its subgroup of $ \sigma $-fixed points. In particular, $ G_n^\sigma = \GL_n(F) $. Let $ N_n $ be the upper triangular maximal unipotent subgroup of $ G_n $. Then we have a character 
\[
    \psi_n:  N_n \to \BC, \qquad ( x_{ i, j } )_{ n \times n } \mapsto \psi \mleft( \sum^{ n - 1 }_{ i = 1 } x_{ i, i + 1 } \mright)
\]
which is trivial on $ N_n^\sigma $. Let $ K_n $ be the standard maximal compact subgroup of $ G_n $:
\[
    K_n = \begin{cases}
        U(n), & \text{if } E = \BC,\\
        \GL_n( \mathcal{O}_E ), & \text{if } E \text{ is non-Archimedean}.
    \end{cases}
\]

Fix the self-dual Haar measure on $F$ with respect to $ \psi' $. For integers $ n, n' \ge 0 $, denote by $ F^{ n \times n' } $ the space of $ n \times  n' $ matrices over $F$ equipped with the product measure, and write $ F^n : = F^{ 1 \times n } $. Fix the Haar measure on $ G_n^\sigma $ to be 
\[
    \od \! g = | g|_F^{ -n } \cdot \prod_{ i, j = 1 }^n \od \! g_{ ij }, \qquad g = ( g_{ ij } )_{ n \times n } \in G_n^\sigma.
\]

Denote by $ \widehat{ E^\times } $ the set of characters of $ E^\times $, not necessarily unitary. For $ \xi \in \widehat{ E^\times } $, let $ \Re( \xi ) $ be the real number such that 
\[
    | \xi(x) | = |x|_E^{ \Re( \xi ) }, \qquad x \in E^\times.
\]
We put $ \xi^\sigma(x): = \xi( \sigma(x) ) $, $ x \in E^\times $. Write $ \As( \xi ) \in \widehat{ F^\times } $ for the restriction of $ \xi $ to $ F^\times $. To shorten the notation, in this paper we write $ \xi(g) = \xi( \det g ) $ and $ |g|_E = | \det g |_E $ for $ \xi \in \widehat{ E^\times } $ and $ g\in G_n $. Likewise, write $ |g|_F = |\det g|_F $ for $ g \in G_n^\sigma $. 

View $ \chi = ( \chi_1, \chi_2, \dots, \chi_n ) \in ( \widehat{ E^\times } )^n $ as a character of the lower triangular Borel subgroup $ \overline{B}_n $ of $ G_n $ in the obvious way, and set
\[
    I( \chi ): = \Ind^{ G_n }_{ \overline{B}_n } \chi \qquad ( \text{normalized smooth induction} ).
\]
For later use put
\[
    \min \Re( \chi ): = \min_{ 1 \le i \le n } \Re( \chi_i ), \quad \max \Re( \chi ): = \max_{ 1 \le i \le n } \Re( \chi_i ).
\]
Let $ \CW( I ( \chi ), \psi_n ) $ denote the Whittaker model of $ I( \chi ) $ with respect to $ ( N_n, \psi_n ) $. For each $ W \in \CW ( I( \chi ), \psi_n ) $ and $ \phi \in \CS( F^n ) $, the Flicker-Asai integral is given by
\begin{equation}
    \label{ASint}
    \oZ( s, W, \phi ): = \int_{ N_n^\sigma \backslash G_n^\sigma } W(g) \phi( e_n g ) |g|_F^s \od \! g
\end{equation}
with $ s \in \BC $ and $ e_n: = ( 0, \dots, 0, 1 ) \in F^n $, where $ \od \! g $ is the quotient measure induced
by the Haar measure on $ G_n^\sigma $ fixed above and the Haar measure on $ N_n^\sigma $:
\[
    \od \! u = \prod_{ 1 \le i < j \le n } \od \! u_{ij}, \qquad u = ( u_{ij} ) \in N_n^\sigma.
\]
The integral \eqref{ASint} converges absolutely for $ \Re(s) $ sufficiently large, more precisely for $ \Re(s) > -2 \min \Re( \chi ) $ (see \cite[Lemma 3.3.1]{BP21}).

For $ W \in \CW( I( \chi ), \psi_n ) $, put $ \widetilde{W}(g): = W( w_n g^\iota ) $, $ g \in G_n $, where $ w_n $ is the anti-diagonal $ n\times n $ permutation matrix, and $ g^\iota: = \trans g^{ -1 } $ denotes the transpose inverse of $g$. Then $ \widetilde{W} \in \CW \mleft( I( \widetilde{ \chi } ), \overline{ \psi }_n \mright) $, where 
\[
    \tilde \chi: = \mleft( \chi_n^{ -1 }, \dots, \chi_1^{ -1 } \mright). 
\]
Let $ \widehat{ \phi } = \CF_{ \psi' }( \phi ) $ be the Fourier transform of $ \phi $ with respect to $ \psi' $, that is,
\[
    \widehat{ \phi }(x): = \int_{ F^n } \phi(y) \psi'( y \trans x ) \od \! y, \qquad x \in F^n. 
\]
By the main result of \cite{BP21}, if $ I( \chi ) $ is irreducible, then  $ \oZ( s, W, \phi ) $ has a meromorphic continuation to $ s \in \BC $ and satisfies the following functional equation.
\begin{equation}
    \label{FE}
    \begin{aligned}
        \frac{ \oZ \mleft( 1 - s, \widetilde W, \widehat{ \phi } \mright) }{ \oL ( 1 - s, I ( \widetilde{ \chi } ), \As ) } = \ & \omega_{ I( \chi ) }( \tau )^{ n - 1 } |\tau|_E^{ n ( n - 1 )( s - 1 / 2 ) / 2 } \lambda_{ E / F }( \psi' )^{ -n ( n - 1 ) / 2 }\\
        & \varepsilon( s, I(\chi), \As, \psi') \frac{ \oZ( s, W, \phi ) }{ \oL( s, I(\chi), \As ) },
    \end{aligned}
\end{equation}
where both sides of \eqref{FE} are holomorphic and we use the following notation:
\begin{itemize}
    \item $ \omega_{ I( \chi ) } = \displaystyle \prod_{ i = 1 }^n \chi_i $ is the central character of $ I( \chi ) $;
    \item $ \lambda_{ E / F }( \psi' ) = \displaystyle \varepsilon \mleft( \frac{1}{2}, \eta_{ E / F }, \psi' \mright) $ is the Langlands constant of $ E / F $, where $ \eta_{ E / F } $ is the quadratic character of $ F^\times $ associated to $ E / F $ via local class field theory;
    \item the local Asai factors are given by 
    \[
        \begin{aligned}
            & \oL( s, I( \chi ), \As ) = \prod^n_{ i = 1 } \oL( s, \As( \chi_i ) ) \cdot \prod_{ 1 \le i < j \le n } \oL \mleft( s, \chi_i \chi_j^\sigma \mright),\\
            & \varepsilon( s, I( \chi ), \As, \psi' ) = \lambda_{ E / F }( \psi' )^{ n ( n - 1 ) / 2 }\prod^n_{ i = 1 } \varepsilon( s, \As( \chi_i ), \psi' ) \cdot \prod_{ 1 \le i < j \le n} \varepsilon \mleft( s, \chi_i \chi_j^\sigma, \psi'_E \mright),
        \end{aligned}
    \]
    where $ \psi'_E: = \psi' \circ \Tr^E_F $.
\end{itemize}
In view of the above, the functional equation \eqref{FE} can also be written as 
\[
    \begin{aligned}
        \oZ \mleft( 1 - s, \widetilde{W}, \widehat{ \phi } \mright) = & \ \omega_{ I( \chi ) } ( \tau )^{ n - 1 } | \tau |_E^{ n ( n - 1 ) ( s - 1 / 2 ) / 2 } \\
        \cdot & \prod^n_{ i = 1 } \gamma( s, \As( \chi_i ), \psi' ) \cdot \prod_{ 1 \le i < j \le n } \gamma \mleft( s, \chi_i \chi_j^\sigma, \psi_E' \mright) \cdot \oZ( s, W, \phi ).
    \end{aligned}
\]
Here and henceforth, the local factors for characters of $E^\times$ and $F^\times$ are defined following Tate \cite{T50, T79}. Noting that $ \psi (x) = \psi'_E( \tau x ) $, $ x\in E $ and using the properties of local $ \varepsilon $-factors as in \cite{T79}, we thus obtain the simpler form
\begin{equation}
    \label{FE_n}
    \oZ \mleft( 1 - s, \widetilde{W}, \widehat{\phi} \mright) = \prod^n_{ i = 1 } \gamma( s, \As( \chi_i ), \psi' ) \cdot \prod_{ 1 \le i < j \le n } \gamma \mleft( s, \chi_i \chi_j^\sigma, \psi \mright) \chi_j( -1 ) \cdot \oZ( s, W, \phi ).
\end{equation}

\subsection{Open orbit intertwining and modifying factors}

We now introduce another type of integral for $ I ( \chi ) $ over the open orbit of $ G_n^\sigma $ acting on a certain variety. The modifying factors arising from the comparison between  such integrals and the Flicker-Asai integrals (in the non-Archimedean case) are compatible with the conjecture given by Coates and Perrin-Riou in \cite{CPR89, C89}, specialized to the case of $p$-adic Asai L-functions. We introduce a $ G_n^\sigma $-variety $ \CX_n $ as follows. Recall that $ G_n^\sigma $ is a spherical subgroup of $ G_n $. Let $ \CB_n: = \overline{B}_n \backslash G_n $ be the flag variety (viewed as a variety over $F$ by Weil restriction), and put
\[
    \CX_n: = \CB_n \times F^n.
\]
The right action of $ G_n^\sigma $ on $ \CX_n $ has a unique Zariski-open orbit with a base point
\begin{equation}
    \label{basept}
    x_n := (\overline{B}_n z_{n}, v_n), 
\end{equation}
where  
\[
    z_n: =
    \begin{bmatrix}
        1_r & \tau w_r \\ 
         & 1_r
    \end{bmatrix}
    \quad \text{resp.} \quad
    \begin{bmatrix}
        1_r & & \tau w_r \\
        & 1 & \\
        & & 1_r
    \end{bmatrix}
\]
for $ n = 2r $ resp. $ 2r + 1 $, and 
\[
    v_n: = ( 1, 1, \dots, 1 ) \in F^n.
\]
Here and thereafter, $ 1_r $ denotes the $ r \times r $ identity matrix. Moreover, the stabilizer of $ x_n $ in $ G_n^\sigma $ is trivial.  

Let $ \chi \in ( \widehat{ E^\times } )^n $ as before. For $ f \in I( \chi ) $ and $ \phi \in \CS( F^n ) $, formally define an integral
\begin{equation}
    \label{openint}
    \Lambda(s, f, \phi):=\int_{G_n^\sigma} f(z_n g) \phi(v_n g) |g|_F^s\od\! g,
\end{equation}
where $ v_n $ is as in \eqref{basept}. Denote by $ W_f \in \CW( I( \chi ), \psi_n ) $ the Whittaker function associated to $f$ and $ \psi $ via the Jacquet integral
\[
    W_f(g) = \int_{ N_n } f( ug ) \overline{ \psi }_n(u) \od \! u
\]
in the sense of holomorphic continuation (see \cite[Theorem 15.4.1]{W92} and \cite[Section 2.7]{BP21}), where the Haar measure on $ N_n $ is induced from the self-dual Haar measures on $E$ with respect to $\psi$. We equip $ \CW ( I( \chi ), \psi_n ) $ with the quotient topology of $ I( \chi ) $ under the Jacquet map
$ f \mapsto W_f $.

Define
\begin{equation}
    \label{minmax'}
    \Omega^n: = \Set{ ( s, \chi ) \in \BC \times ( \widehat{ E^\times } )^n | -2 \min \Re( \chi ) < \Re(s) < 1 - 2 \max \Re( \chi ) },
\end{equation}
and for $ \chi \in ( \widehat{ E^\times } )^n $ define 
\[
    \Omega^n_\chi: = \Set{ s \in \BC | ( s, \chi ) \in \Omega^n }.
\]
Note that $ \Omega^n_{ \chi } $ may be empty. It is easy to see that 
\[
    \Omega^n_{ \widetilde{ \chi } } = \Set{ 1 - s | s \in \Omega^n_\chi }.
\] 

Our main result on the modifying factors for Flicker-Asai periods is as follows.  

\begin{thml}[${\rm MF}_n$] \label{thm:MF_n}
Assume that $(s, \chi)\in \Omega^n$, $f\in I(\chi)$ and $\phi\in \CS( F^n)$. Then 
\[
    \begin{aligned}
        \Lambda( s, f, \phi ) = \ & | 1 - \tau^2 |_F^{ - \lfloor n^2 / 4 \rfloor } \mleft| \frac{ 2\tau^2 }{ 1 - \tau^2 } \mright|_F^{ \delta( n, s ) } \cdot \prod_{ i = 1 }^{ \lfloor n/2 \rfloor } \chi_i \chi_{ n + 1 - i }^{ -1 }( 1 - \tau ) \chi_i \mleft( \frac{ 2\tau^2 }{ 1 - \tau^2 } \mright)\\
        \cdot & \prod_{ i = 1 }^{ \lfloor n/2 \rfloor } \gamma( s, \As( \chi_i ), \psi' ) \cdot \prod_{ 1 \le i < j \le n - i }\gamma( s, \chi_i \chi_j^\sigma, \psi ) \chi_j( -1 ) \cdot \oZ( s, W_f, \phi ),
    \end{aligned}
\]
where $ \displaystyle \delta( n, s ) = \mleft\lfloor \frac{n}{2} \mright\rfloor \mleft( s - \mleft\lfloor \frac{ n + 1 }{2} \mright\rfloor \mright) $. The defining integrals \eqref{openint} and \eqref{ASint} of both sides converge absolutely. 
\end{thml}

Note that for $ ( s, \chi ) \in \Omega^n $, we have
\[
    0 < \Re(s) + 2 \Re( \chi_i ) < 1, \quad 0 < \Re(s) + \Re( \chi_i ) + \Re( \chi_j ) < 1
\]
for all $ 1 \le i, j \le n $. In particular, the local $ \gamma $-factors occurring in our main results are holomorphic and nonvanishing on $ \Omega^n $. As in the Rankin-Selberg (\cite{LLSS23}), Jacquet-Shalika (\cite{JLST26a}), and Bump-Friedberg (\cite{JLS26}) cases, the comparison in the Asai case is carried out inductively via the theory of Godement sections.  

Now we introduce the functional equation for $ \Lambda(s, f, \phi ) $.  For $ f \in I( \chi ) $ put $ \widetilde{f}(g): = f ( w_n g^\iota ) $, $ g \in G_n $. Then $ \widetilde{f} \in I ( \widetilde{ \chi } ) $, and we have
\[
    \widetilde{ W_f } = W_{ \widetilde{f} } \in \CW \mleft( I ( \widetilde{ \chi } ), \overline{ \psi }_n \mright).
\]
Here and thereafter, by abuse of notation we write $ W_{ \widetilde{f} } $ for the Whittaker function associated to $ \widetilde{f} $ and $ \overline{ \psi } $, which should not cause any confusion. 

\begin{thml}[${\rm FE}'_n$] 
    \label{thm:FE'_n}
    Assume that $ ( s, \chi ) \in \Omega^n $, $ f \in I( \chi ) $ and $ \phi \in \CS( F^n ) $. Let $ \tau_0: = \displaystyle \frac{ 1-\tau^2 }{ 2\tau^2 } $. Then
    \begin{equation}
        \label{eq:FE'}
        \begin{aligned}
            \Lambda \mleft( 1 - s, \widetilde{f}, \widehat{ \phi } \mright) = \ & \mleft| \tau_0 \mright|_F^{ \lfloor n / 2 \rfloor ( 2 s - 1 ) } \cdot \prod_{ i = 1 }^{ \lfloor n / 2 \rfloor } \chi_i \chi_{ n + 1 - i } \mleft( \tau_0 \mright) \\ \cdot & \kappa( s, \chi, \psi' ) \cdot \prod^{ \lfloor n / 2 \rfloor }_{ i = 1 } \gamma( s, \chi_i \chi_{ n + 1 - i }^\sigma, \psi ) \chi_{ n + 1 - i }( -1 ) \cdot \Lambda( s, f, \phi ),
        \end{aligned}
    \end{equation}
    where
    \[
        \kappa( s, \chi, \psi' ): = 
        \begin{cases}
            1, & \text{if } n = 2r,\\
            \gamma( s, \As( \chi_{ r + 1 } ), \psi' ), & \text{if } n = 2r + 1,
        \end{cases}
    \] 
    and the defining integrals of both sides converge absolutely.
\end{thml}

We emphasize that our proofs of $ ( {\rm MF}_n ) $ and  $ ( {\rm FE}'_n ) $ do not rely on the previously established functional equation \eqref{FE_n}. Conversely, combining these two results, we recover \eqref{FE_n} in the region $ \Omega^n $.

\section{Open orbit integrals}

In this section we prove $ ( \mathrm{FE}_n' ) $, assuming that the integrals involved converge absolutely. The absolute convergence needed to justify the computations will be established in Section~\ref{subsec: FE'}. The basic idea is to apply Tate's thesis \cite{T50} to a maximal torus of $ G_n^\sigma $ that is conjugated into $ \overline{B}_n $ by $ z_n $. We treat the even and odd cases simultaneously.

\subsection{Notation and auxiliary constructions}

In the rest of this section, suppose that $ n \geq 2 $ and put $ r = \displaystyle \mleft\lfloor \frac{n}{2} \mright\rfloor $. Define the commutative $ F $-algebra
\[
    \CT_n :=
    \begin{cases}
        E^r, & \text{if } n = 2r,\\
        E^r \times F, & \text{if } n = 2r + 1.
    \end{cases}
\]
The addition and multiplication on $ \CT_n $ are defined componentwise, with the natural diagonal $F$-algebra structure. For $ a \in \CT_n $, write 
\[
    a =
    \begin{cases}
        ( a_1, \dots, a_r ), & \text{if } n = 2r,\\
        ( a_1, \dots, a_r, u ), & \text{if } n = 2r + 1 
    \end{cases},
    \qquad
    a_i = x_i + \tau y_i \in E, \quad x_i, y_i, u \in F.
\]
Put $ x = ( x_1, \dots, x_r ) $ and $ y = ( y_1, \dots, y_r ) $. Define an $ F $-algebra embedding by
\[
    \alpha: \CT_n \to F^{ n \times n }, \qquad a \mapsto
    \begin{cases}
        \begin{bmatrix}
            \diag(x) & \tau^2 \diag(y) w_r\\
            w_r \diag(y) & w_r \diag(x) w_r
        \end{bmatrix}
        , & \text{if } n = 2r,\\[2.5ex]
        \begin{bmatrix}
            \diag(x) & & \tau^2 \diag(y) w_r\\
            & u &\\
            w_r \diag(y) & & w_r \diag(x) w_r
        \end{bmatrix}
        , & \text{if } n = 2r + 1.
    \end{cases}
\]
For each $ a \in \CT_n $, we write $ \theta(a) = ( x, y ) $ if $ n = 2r $, and $ \theta(a) = ( x, u, y ) $ if $ n = 2r + 1 $. Let $ T_n = \alpha \mleft( \CT_n^\times \mright) $. Then $ T_n $ is a maximal $F$-torus of $ G_n^\sigma $. Moreover, it is conjugated into $ \overline{B}_n $ by $ z_n $. For each $ a \in \CT_n^\times $, we have
\[
    z_n \alpha( a ) z_n^{-1} =
    \begin{cases}
        \displaystyle
        \begin{bmatrix}
            \diag( x + \tau y ) &\\
            w_r \diag(y) & w_r \diag( x - \tau y ) w_r
        \end{bmatrix}, & \text{if } n = 2r,\\[2.5ex]
        \displaystyle
        \begin{bmatrix}
            \diag( x + \tau y ) & &\\
            & u &\\
            w_r \diag(y) & & w_r \diag( x - \tau y ) w_r
        \end{bmatrix}, & \text{if } n = 2r + 1.
    \end{cases}
\]
Since the modulus character $ \delta_{ \overline{B}_n } $ is trivial on $ z_n T_n z_n^{-1} $, for $ f \in I( \chi ) $, $ g \in G_n $ and $ a \in \CT_n^\times $, we obtain
\begin{equation}
    \label{zaz2r}
    f( z_n \alpha( a ) g ) = K_1( \chi, a ) f( z_n g ),
\end{equation}
where
\[
    K_1( \chi, a ): =
    \begin{cases}
        \displaystyle\prod_{i=1}^r \chi_i \chi_{n+1-i}^\sigma( a_i ), & \text{if } n = 2r,\\
        \displaystyle\chi_{r+1}( u ) \cdot \prod_{i=1}^r \chi_i \chi_{n+1-i}^\sigma( a_i ), & \text{if } n = 2r + 1.
    \end{cases}
\]

To apply Tate's thesis to the integration over $ T_n $, we first specify the relevant additive characters, Haar measures, and absolute values. We define an additive character $ \psi_\CT $ on $ \alpha( \CT_n ) $ by
\[
    \psi_\CT ( \alpha( a ) ) := \prod_{ i = 1 }^r \psi( a_i ) \quad \text{resp.} \quad \prod_{ i = 1 }^r \psi( a_i ) \cdot \psi'( u ), 
\]
for $ n = 2r $ resp. $ 2r + 1 $. We now fix the Haar measure on $ E $ that is self-dual with respect to $ \psi $.

\begin{prpl}
    \label{prop-self-dual}
    Denote by $ \od \! z $ the self-dual Haar measure on $E$ with respect to $ \psi $. Writing $ z = x + \tau y $ with $ x, y \in F $, we have
    \[
        \od \! z = \mleft| 2\tau^2 \mright|_F \od\! x \od\! y,
    \]
    where $ \od\! x $ and $ \od\! y $ are self-dual with respect to $ \psi' $.
\end{prpl}

\begin{proof}
    Let $ \od\! z = c \od\! x \od\! y $ for some $ c > 0 $. For $ z = x + \tau y $ and $ z' = x' + \tau y' $, we have
    \[
        \psi( zz' ) = \psi'\mleft( 2\tau^2 ( xy' + yx' ) \mright).
    \]
    For $ f \in \CS(E) $, put $ \Phi( x, y ) = f( x + \tau y ) $, and denote by $ \widehat{\Phi} $ its Fourier transform on $ F^2 $ with respect to $ \psi' $. Then
    \[
        \CF_\psi f( x' + \tau y' ) = c \widehat{ \Phi } \mleft( 2 \tau^2 y', 2 \tau^2 x' \mright).
    \]
    Consequently,
    \[
        \begin{aligned}
            \CF_{ \overline{ \psi } }\CF_\psi f( x + \tau y )
            = \ & c^2 \int_{F^2} \widehat{\Phi}\mleft( 2\tau^2 y', 2\tau^2 x' \mright) \overline{ \psi' } \mleft( 2\tau^2 ( x'y + y'x ) \mright) \od\! x' \od\! y'\\
            = \ & c^2 \mleft| 2\tau^2 \mright|_F^{ -2 } \int_{ F^2 } \widehat{\Phi}( u, v ) \overline{\psi'}( ux + vy ) \od\! u \od\! v\\
            = \ & c^2 \mleft| 2\tau^2 \mright|_F^{ -2 } f( x + \tau y ),
        \end{aligned}
    \]
    where the second equality follows by the change of variables $ ( u, v ) \mapsto \mleft( 2\tau^2 y', 2\tau^2 x' \mright) $, and the last equality follows from Fourier inversion on $ F^2 $. Since $ \od\! z $ is self-dual with respect to $ \psi $, Fourier inversion on $ E $ gives $ \CF_{\bar\psi}\CF_\psi f = f $. Thus $ c = \mleft| 2\tau^2 \mright|_F $.
\end{proof}

Let $ \od \! \alpha(a) $ denote the Haar measure on $ \alpha( \CT_n ) $ that is self-dual with respect to the additive character $ \psi_\CT $. By the preceding proposition,
\begin{equation}
    \label{haar}
    \od\! \alpha(a) = \mleft| 2\tau^2 \mright|_F^r \od\! \theta( a ),
\end{equation}
where the measure on the right-hand side is the product Haar measure on $ F^n $ that is self-dual with respect to $ \psi' $.
We equip $ T_n $ with the Haar measure
\[
    \od^\times \! \alpha(a) = \prod_{ i = 1 }^r \frac{ \od \! a_i }{ | a_i |_E } \quad \text{resp.} \quad \prod_{ i = 1 }^r \frac{ \od \! a_i }{ | a_i |_E } \cdot \frac{ \od \! u }{ | u |_F },
\]
for $ n = 2r $ resp. $ 2r + 1 $. Here, $ \od \! a_i $ and $ \od \! u $ denote the self-dual additive Haar measures on $E$ and $F$, respectively. The absolute value on $ T_n $ is obtained by restriction from $ G_n^\sigma $. To be  more precise, we have
\[
    | \alpha( a ) |_F = \prod_{ i = 1 }^r | a_i |_E \quad \text{resp.} \quad \prod_{ i = 1 }^r | a_i |_E \cdot | u |_F,
\]
for $ n = 2r $ resp. $ 2r + 1 $. In other words, the absolute value satisfies 
\[
    \od^\times \! \alpha(a) = \frac{ \od \! \alpha(a) }{ | \alpha(a) |_F }.
\]

In preparation for establishing the functional equations for $ \Lambda( s, f, \phi ) $, we introduce some matrices and identities that will be employed later. For $ n = 2r $ resp. $ n = 2r + 1 $, we define the following matrices.
\begin{itemize}
    \item $ \mathscr{t}_n := 2\tau^2 1_n $ resp. $ \diag( 2\tau^2 1_r, 1, 2\tau^2 1_r ) $.
    \item $ \mathscr{k}_n :=
        \begin{bmatrix}
            1_r & w_r\\
            1_r & \tau^2 w_r
        \end{bmatrix}
        $ resp. $
        \begin{bmatrix}
            1_r & & w_r\\
            & 1 &\\
            1_r & & \tau^2 w_r
        \end{bmatrix}
        $.
    \item $ \mathscr{s}_n :=
        \begin{bmatrix}
            & 1_r\\
            1_r &
        \end{bmatrix}
        $ resp. $
        \begin{bmatrix}
            & & 1_r\\
            & 1 &\\
            1_r & &
        \end{bmatrix}
        $.
    \item $ \mathscr{x}_{n} :=
        \begin{bmatrix}
            ( 1+\tau^2 ) 1_r & 2\tau^2 w_r\\
            2w_r & ( 1+\tau^2 ) 1_r
        \end{bmatrix}
        $ resp. $
        \begin{bmatrix}
            ( 1+\tau^2 ) 1_r & & 2\tau^2 w_r\\
            & 1 &\\
            2w_r & & ( 1+\tau^2 ) 1_r
        \end{bmatrix}
        $.
    \item $ \mathscr{d}_n :=
        \begin{bmatrix}
            \displaystyle \frac{2}{1-\tau^2} \cdot 1_r & \displaystyle \frac{ 1 + \tau^2 }{ 1 - \tau^2 } w_r\\[2ex]
            \displaystyle - \frac{ 1 + \tau^2 }{ 1 - \tau^2 } w_r & \displaystyle - \frac{ 2\tau^2 }{ 1 - \tau^2 } \cdot 1_r
        \end{bmatrix}
        $ resp. $
        \begin{bmatrix}
            \displaystyle \frac{2}{1-\tau^2} \cdot 1_r & & \displaystyle \frac{ 1 + \tau^2 }{ 1 - \tau^2 } w_r\\
             & 1 &\\
            \displaystyle - \frac{ 1 + \tau^2 }{ 1 - \tau^2 } w_r & & \displaystyle - \frac{ 2\tau^2 }{ 1 - \tau^2 } \cdot 1_r
        \end{bmatrix}
        $.
\end{itemize}
The matrices defined above satisfy the following identities.
\begin{enumerate}
    \item[\refstepcounter{equation}\label{kn1}(\theequation)] $ v_n \alpha( a ) = \theta( a ) \mathscr{k}_n$, $ a \in \CT_n $.
    \item[\refstepcounter{equation}\label{kn1.5}(\theequation)] $ \psi' \mleft( \theta( a' ) \mathscr{t}_n \mathscr{s}_n \trans \theta(a) \mright) = \psi_\CT \mleft( \alpha( a' ) \alpha(a) \mright) $, $ a, a' \in \CT_n $.
    \item[\refstepcounter{equation}\label{kn2}(\theequation)] $ \mathscr{x}_{n} = \mleft( \mathscr{k}_n^{ -1 } \mathscr{s}_n \mathscr{k}_n^{ \iota } w_n \mright)^{ -1 } $.
    \item[\refstepcounter{equation}\label{kn2.5}(\theequation)] $ w_n z_n^\iota \trans \mathscr{d}_n z_n^{ -1 } =
    \begin{bmatrix}
        \displaystyle \frac{ 1 - \tau }{ 1 + \tau } 1_r & \\[2ex]
        \displaystyle \frac{2}{ 1 -\tau^2 } w_r & \displaystyle -\frac{ 1 + \tau }{ 1 - \tau }  1_r
    \end{bmatrix}
    $ resp. $
    \begin{bmatrix}
        \displaystyle \frac{ 1 - \tau }{ 1 + \tau } 1_r & & \\
         & 1 & \\
        \displaystyle \frac{2}{ 1 -\tau^2 } w_r & & \displaystyle -\frac{ 1 + \tau }{ 1 - \tau }  1_r
    \end{bmatrix}
    $, for $ n = 2r $ resp. $ 2r + 1 $.
    \item[\refstepcounter{equation}\label{kn4}(\theequation)] $ v_n \mathscr{d}_n = v_n $.
\end{enumerate}
According to \eqref{kn2.5}, for each $ f \in I( \chi ) $ and $ g \in G_n $,
\begin{equation}
    \label{kn3}
    \begin{aligned}
        \widetilde{f}( z_n g ) = & \ f( w_n z_n^\iota g^\iota )
        = \prod_{i=1}^r \chi_i\mleft( \frac{1-\tau}{1+\tau} \mright)\chi_{n+1-i}\mleft( -\frac{1+\tau}{1-\tau} \mright) \cdot f\mleft( z_n \mathscr{d}_n^\iota g^\iota \mright)\\
        = & \  : K_2( \chi ) f\mleft( z_n \mathscr{d}_n^\iota g^\iota \mright).
    \end{aligned}
\end{equation}

\subsection{Formal computation for \texorpdfstring{$ ( {\rm FE}_n' ) $}{FE'n}}
\label{subsec:formal-cpt}
For a Schwartz function $ \phi \in \CS( F^n ) $, define $ \phi_\alpha \in \CS \mleft( \alpha( \CT_n ) \mright) $ by
\[
    \phi_\alpha( \alpha( a ) ) = \phi( \theta( a ) ).
\]
We now relate the Fourier transform on $ \alpha( \CT_n ) $ to that on $ F^n $. For $ h \in G_n^\sigma $, we use the action $ ( h. \phi )(x): = \phi( x h ) $ on $ \CS( F^n ) $.

\begin{prpl}
    \label{prplftof2r}
    Let $ \phi \in \CS( F^n ) $ and $ g \in G_n^\sigma $. Then, for every $ a \in \CT_n $, we have
    \begin{equation}
        \label{phivnagiskngphiEa}
        \phi ( v_n \alpha(a) g ) = \mleft( ( \mathscr{k}_n g ).\phi \mright)_\alpha( \alpha(a) )
    \end{equation}
    and
    \begin{equation}
        \label{ftof2r}
        \CF_{ \psi_\CT } ( ( (\mathscr{k}_n g). \phi )_\alpha )( \alpha(a) )
        = \mleft| \frac{ 2 \tau^2 }{ 1 - \tau^2 } \mright|_F^r |g|_F^{ -1 } \CF_{ \psi' } \phi \mleft( v_n \trans \mleft( g^{-1}\alpha( a )\mathscr{t}_n\mathscr{x}_{n}^{-1} \mright) \mright).
    \end{equation}
\end{prpl}

\begin{proof}
    The first assertion follows directly from \eqref{kn1} and the definition of $ \phi_\alpha $. For the second assertion, applying the Fourier transform on $ \alpha( \CT_n ) $ and using \eqref{kn1.5} and \eqref{haar}, we have
    \[
        \begin{aligned}
            \CF_{ \psi_\CT } \mleft( \mleft( (\mathscr{k}_n g).\phi \mright)_\alpha \mright)( \alpha( a ) ) = & \int_{ \alpha( \CT_n ) } \phi\mleft( \theta( a' )\mathscr{k}_ng \mright) \psi_\CT \mleft( \alpha( a' )\alpha( a ) \mright) \od\! a'\\
            = & \  \mleft| 2\tau^2 \mright|_F^r \int_{F^n} \phi\mleft( x'\mathscr{k}_ng \mright)
            \psi'\mleft( x'\mathscr{t}_n\mathscr{s}_n\trans \theta( a ) \mright)\od\! x'.
        \end{aligned}
    \]
    Making the change of variables $ x' \mapsto x'g^{ -1 } \mathscr{k}_n^{ -1 } $ with $ \mleft| \mathscr{k}_n \mright|_F = \mleft| 1-\tau^2 \mright|_F^r $ yields
    \[
        \begin{aligned}
            \CF_{ \psi_\CT } ( ( (\mathscr{k}_ng).\phi )_\alpha )( \alpha(a) ) = & \  \mleft| \frac{ 2\tau^2 }{ 1 - \tau^2 } \mright|_F^r |g|_F^{ -1 } \int_{ F^n } \phi( x' ) \psi' \mleft( x' g^{ -1 } \mathscr{k}_n^{ -1 } \mathscr{t}_n \mathscr{s}_n \trans \theta(a) \mright) \od \! x'\\
            =&  \  \mleft| \frac{ 2\tau^2 }{ 1 - \tau^2 } \mright|_F^r |g|_F^{ -1 } \int_{ F^n } \phi( x' ) \psi' \mleft( x' g^{ -1 } \alpha(a) \mathscr{t}_n \mathscr{x}_{n}^{ -1 } \trans v_n \mright) \od \! x'\\
            =&  \  \mleft| \frac{ 2\tau^2 }{ 1 - \tau^2 } \mright|_F^r |g|_F^{ -1 } \CF_{ \psi' } \phi \mleft( v_n \trans \mleft( g^{ -1 } \alpha(a) \mathscr{t}_n \mathscr{x}_{n}^{ -1 } \mright) \mright),
        \end{aligned}
    \]
    where the second equality follows from \eqref{kn1}, \eqref{kn2}.
\end{proof}

Assuming absolute convergence, we now establish the functional equation for $ \Lambda( s, f, \phi ) $ by applying Proposition \ref{prplftof2r} and Tate's thesis. By the quotient integration formula, we have
\[
    \begin{aligned}
        \Lambda( s, f, \phi ) =& \int_{ G_n^\sigma } f( z_n g ) \phi( v_n g ) |g|_F^s \od \! g\\
        =& \int_{ T_n \backslash G_n^\sigma } \int_{ T_n } f( z_n h g ) \phi( v_n h g ) | hg |_F^s \od^\times\! h \od\! g.
    \end{aligned}
\]
Using the parametrization $h=\alpha(a)$ and identities \eqref{zaz2r} and \eqref{phivnagiskngphiEa}, we obtain
\begin{equation}
    \label{pretate}
    \begin{aligned}
        \Lambda( s, f, \phi ) = \int_{ T_n \backslash G_n^\sigma }\mleft( \int_{ T_n } K_1( \chi, a ) \mleft( ( \mathscr{k}_n g ). \phi \mright)_\alpha( \alpha( a ) ) \mleft| \alpha( a ) \mright|_F^s \od^\times \! \alpha(a) \mright) f( z_n g ) \mleft| g \mright|_F^s \od\! g.
    \end{aligned}
\end{equation}
Applying Tate's local functional equation to the inner integral in \eqref{pretate}, we obtain
\begin{equation}
    \label{tate}
    \begin{aligned}
        & \kappa( s, \chi, \psi' ) \prod_{ i = 1 }^r \gamma( s, \chi_i \chi_{ n + 1 - i }^\sigma, \psi ) \cdot \int_{ T_n } K_1( \chi, a ) \mleft( ( \mathscr{k}_n g ). \phi \mright)_\alpha ( \alpha(a) ) |\alpha(a)|_F^s \od^\times \! \alpha(a)\\
        = & \int_{ T_n } K_1 \mleft( \chi^{ -1 }, a \mright) \CF_{ \psi_\CT } ( ( ( \mathscr{k}_n g ). \phi )_\alpha ) ( \alpha(a) ) | \alpha(a) |_F^{ 1 - s } \od^\times \! \alpha(a),
    \end{aligned}
\end{equation}
where $ \chi^{-1} = \mleft( \chi_1^{ -1 }, \dots, \chi_n^{ -1 } \mright) $. Putting together \eqref{pretate} and \eqref{tate} gives
\begin{equation}
    \label{tatethesisthen}
    \begin{aligned}
        & \kappa( s, \chi, \psi' ) \prod_{ i = 1 }^r \gamma( s, \chi_i \chi_{ n + 1 - i }^\sigma, \psi ) \cdot \Lambda( s, f, \phi )\\
        =& \int_{ T_n \backslash G_n^\sigma } \mleft( \int_{ T_n } K_1 \mleft( \chi^{ -1 }, a \mright) \CF_{ \psi_\CT } ( ( ( \mathscr{k}_n g ).\phi )_\alpha )( \alpha(a) ) | \alpha( a ) |_F^{ 1 - s } \od^\times \! \alpha(a) \mright) f( z_n g ) |g|_F^s \od\! g.
    \end{aligned}
\end{equation}
Applying \eqref{zaz2r} again, we see that
\begin{equation}
    \label{a-1f}
    K_1 \mleft( \chi^{ -1 }, a \mright) f( z_n g ) = K_1 \mleft( \chi, a^{-1} \mright) f( z_n g ) = f \mleft( z_n \alpha( a )^{ -1 } g \mright).
\end{equation}

We now retrace the preceding computation to obtain an iterated integral over $ T_n \backslash G_n^\sigma $
and $ T_n $, using \eqref{ftof2r} and \eqref{a-1f}. We have
\begin{equation}
    \label{zn(x-1t)g}
    \begin{aligned}
    & \kappa( s, \chi, \psi' ) \prod_{ i = 1 }^r \gamma \mleft( s, \chi_i \chi_{ n + 1 - i }^\sigma, \psi \mright) \Lambda( s, f, \phi )\\
    = \ & \mleft| \frac{ 2 \tau^2 }{ 1 - \tau^2 } \mright|_F^r \int_{ T_n \backslash G_n^\sigma } \int_{ T_n } \CF_{ \psi' } \phi \mleft( v_n \trans \mleft( g^{ -1 } h \mathscr{t}_n \mathscr{x}_{n}^{ -1 } \mright) \mright) f( z_n h^{ -1 } g ) \mleft| h^{ -1 } g \mright|_F^{ s - 1 } \od^\times \! h \od \! g\\
    = \ & \mleft| \frac{ 2 \tau^2 }{ 1 - \tau^2 } \mright|_F^r \int_{ T_n \backslash G_n^\sigma } \int_{ T_n } \CF_{ \psi' } \phi \mleft( v_n h^\iota g^\iota \mright) f\mleft( z_n \mleft( \mathscr{x}_{n}^{ -1 } \mathscr{t}_n \mright) h g \mright) \mleft| \mathscr{x}_{n}^{ -1 } \mathscr{t}_n h g \mright|_F^{ s - 1 } \od^\times \! h \od \! g\\
    = \ & \mleft| \frac{ 2 \tau^2 }{ 1 - \tau^2 } \mright|_F^{ r ( 2s - 1 ) } \int_{ G_n^\sigma } \CF_{ \psi' } \phi \mleft( v_n g^\iota \mright) f \mleft( z_n \mleft( \mathscr{x}_{n}^{ -1 } \mathscr{t}_n \mright) g \mright) |g|_F^{ s - 1 } \od\! g,
\end{aligned}
\end{equation}
where in the second equality we make the change of variables $ h \mapsto \mathscr{x}_n \mathscr{t}_n^{ -1 } h^{ -1 } $. Since $ \mathscr{x}_n^{ -1 } \mathscr{t}_n \in T_n $, it follows from \eqref{zaz2r} that
\[
    f \mleft( z_n \mleft( \mathscr{x}_{n}^{ -1 } \mathscr{t}_n \mright) g \mright) = \prod_{ i = 1 }^r \chi_i \chi_{ n + 1 - i }^\sigma \mleft( \frac{ 2 \tau^2 }{ ( 1 + \tau )^2 } \mright) \cdot f( z_n g ) =: K_3( \chi ) f( z_n g ).
\]
Substituting this identity into \eqref{zn(x-1t)g} and making the change of variables $ g \mapsto \mathscr{d}_n^\iota g^\iota $, we obtain
\[
    \begin{aligned}
        & \kappa( s, \chi, \psi' ) \prod_{ i = 1 }^r \gamma \mleft( s, \chi_i \chi_{ n + 1 - i }^\sigma, \psi \mright) \Lambda( s, f, \phi )\\
        = \ & \mleft| \frac{2\tau^2}{1-\tau^2} \mright|_F^{r(2s-1)} K_3( \chi ) \int_{G_n^\sigma} \CF_{\psi'}\phi\mleft( v_n \mathscr{d}_n g \mright) f\mleft( z_n \mathscr{d}_n^\iota g^\iota \mright) \mleft| \mathscr{d}_n g \mright|_F^{1-s} \od\! g.
    \end{aligned}
\]
Here, $ | \mathscr{d}_n |_F = 1 $. By \eqref{kn3}, \eqref{kn4}, we have
\[
    \begin{aligned}
        &\kappa( s, \chi, \psi' ) \prod_{ i = 1 }^r \gamma \mleft( s, \chi_i \chi_{ n + 1 - i }^\sigma, \psi \mright) \Lambda( s, f, \phi )\\
        = \ & \mleft| \frac{ 2 \tau^2 }{ 1 - \tau^2 } \mright|_F^{ r ( 2s - 1 ) } K_3( \chi ) K_2( \chi )^{ -1 } \int_{ G_n^\sigma } \CF_{ \psi' } \phi \mleft( v_n g \mright) \widetilde{f} \mleft( z_n g \mright) \mleft| g \mright|_F^{ 1 - s } \od\! g\\
        = \ & \mleft| \frac{ 2 \tau^2 }{ 1 - \tau^2 } \mright|_F^{ r ( 2s - 1 ) } \prod_{ i = 1 }^r \chi_i \mleft( \frac{ 2 \tau^2 }{ 1 - \tau^2 } \mright) \cdot \prod_{ i = n + 1 - r }^n \chi_i \mleft( -\frac{ 2 \tau^2 }{ 1 - \tau^2 } \mright) \cdot \Lambda \mleft( 1 - s, \widetilde{f}, \CF_{ \psi' } \phi \mright).
    \end{aligned}
\]
This completes the formal computation of $ ( {\rm FE}'_n ) $ under the assumption of absolute convergence.

\section{Inductions}

In this section, we use Godement sections to carry out the computations needed for the induction. The argument is
divided into two parts. On the $\oZ$-side, we complete the entire computation, including the proof of convergence. On the $\Lambda$-side, we carry out only the formal computation; the analytic foundations of this part will be established in Section \ref{subsec: L-side-convergence}.

A similar argument, using inductive methods, has been employed to study modifying factors for the Rankin–Selberg (\cite{LLSS23}), Jacquet–Shalika (\cite{JLST26a}), Friedberg–Jacquet (\cite{JLST26b, LS25}), and Bump–Friedberg (\cite{JLS26}) integrals. Explicit recurrence relations have been obtained in the Rankin–Selberg, the Jacquet–Shalika and the Bump–Friedberg cases. Among these works, \cite{JLS26} provides a particularly close model for the present argument. We therefore follow its inductive approach.

\subsection{A uniform right-translation estimate}

The absolute convergence and holomorphy of the Flicker-Asai integral have been established in \cite[Lemma 3.3.1]{BP21}. Following the approach of \cite[Section 2.2]{JLS26}, we establish an additional uniform estimate for Whittaker functions under right translations, which will play a key role in the subsequent application of Fubini's theorem.

For $ \mu \in \BR^n $, let $ \mathcal{C}_\mu: = \mathcal{C}_\mu( N_n \backslash G_n, \psi_n ) $ denote the Whittaker function space defined in \cite[Section 2.5]{BP21}, equipped with its standard locally convex topology. Following the order convention of \cite[Section 2.1]{JLS26}, for $ \lambda, \mu \in \BR^n $, we write $ \lambda \prec \mu $ if
\[
    \lambda - \mu = \sum_{i = 1}^{n - 1} c_i \epsilon_i,
\]
where $ c_i > 0 $ and $\epsilon_i = (0, \dots, 0, 1, -1, 0, \dots, 0)$ is the $i$-th simple root. For $ \mu\in\BR^n $, let $ w \in \mathfrak{S}_n $ be a permutation such that $ \mu_{ w(1) } \leq \cdots \leq \mu_{ w(n) } $, and put
\[
    | \mu | = \mleft( \mu_{ w(1) }, \ldots, \mu_{ w(n) } \mright).
\]
Set
\[
    \rho_n = ( \rho_{ n, 1 }, \dots, \rho_{ n, n } ): = \mleft( \frac{ n - 1 }{2}, \frac{ n - 3 }{2}, \dots, \frac{ 1 - n }{2} \mright).
\]

For $ x \in G_n $, write
\[
    x = uak, \qquad u \in N_n, \quad a = \operatorname{diag}( a_1, \dots, a_n ), \quad k \in K_n,
\]
according to the Iwasawa decomposition. For $ R > 0 $, define
\begin{equation}
    \label{E-mu-R}
    \mathcal{E}_{ \mu, R }(x): = \prod_{ i = 1 }^{n} |a_i|_E^{ |\mu|_i + \rho_{ n, i } } \cdot \prod_{ i = 1 }^{ n - 1 } \mleft( 1 + \mleft| \frac{a_i}{ a_{ i + 1 } } \mright|_E \mright)^{ -R }.
\end{equation}
It is well-defined since the absolute values $|a_i|_E$ are independent of the choice of the Iwasawa decomposition. By the standard estimate for Whittaker functions \cite[Lemma 2.5.1]{BP21}, for every $ R, d > 0 $, there exists a continuous seminorm $ \widetilde{p}_{ R, d } $ on $ \mathcal{C}_\mu $ such that
\[
    |W(x)| \leq \widetilde{p}_{ R, d }(W) \mathcal{E}_{ \mu, R }(x) \sigma_{ \mathrm{BP} }(a)^{ -d }, \qquad W \in \mathcal{C}_\mu, \quad x \in G_n,
\]
where $ \sigma_{ \mathrm{BP} } $ denotes the log-norm function introduced in \cite[Section 2.1]{BP21}. By definition, $ \sigma_{ \mathrm{BP} }(g) \geq 1 $ for every $ g \in G_n $. Taking $ d = 1 $, we obtain
\[
    |W(x)| \leq \widetilde{p}_{ R, 1 }(W) \mathcal{E}_{ \mu, R }(x), \qquad W \in \mathcal{C}_\mu, \quad x \in G_n.
\]
Consequently, the seminorm
\begin{equation}
    \label{seminorm-p}
    p_R(W):= \sup_{ x \in G_n } \frac{ |W(x)| }{ \mathcal{E}_{ \mu, R }(x) }
\end{equation}
is finite and continuous on $ \mathcal{C}_\mu $.

For any measurable Whittaker function $ W $ and $ \phi \in \CS( F^n ) $, we use the same notation as in \eqref{ASint}:
\[
    \oZ(s,W,\phi): = \int_{ N_n^\sigma \backslash G_n^\sigma }
    W(g) \phi ( e_n g ) |g|_F^s \, \od \! g,
\]
whenever it converges absolutely. We put
\[
    \oZ_{\mathrm{abs}}( s, W, \phi ): = \int_{ N_n^\sigma \backslash G_n^\sigma } | W(g) \phi( e_n g ) | |g|_F^{ \Re(s) } \od \! g.
\]
We use the subscript $\mathrm{abs}$ to denote the corresponding absolute-value integral whenever it is defined.

For any local field $ K $ and matrix $ x \in K^{ m \times m' } $, define
\[
    \lVert x \rVert_K: = 
    \begin{cases}
        \displaystyle \mleft( \sum_{ 1 \le i \le m, 1 \le j \le m' } | x_{ij} |^2 \mright)^{ \dim_\BR K / 2 }, & \text{if } K = \BR \text{ or } \BC,\\
        \displaystyle \max_{ 1 \le i \le m, 1 \le j \le m' } \mleft\{ | x_{ij} |_K \mright\}, & \text{if } K \text{ is non-Archimedean}.
    \end{cases}
\]
Thus $ \|x\|_E = \| x \|_F^2 $ for all $ x \in F^{ m \times m' } $. Following \cite[Section 3.1]{J09} and \cite[Lemma 5.2]{JLS26}, for $ g \in G_n $,
put
\[
    \| g \|_{ \mathrm{HC} } := \| g \|_E + \mleft\| g^{-1} \mright\|_E.
\]
For any subset $ I \subset \BR $, write
\[
    \mathcal{H}_I
    :=\{s\in\BC:\Re(s)\in I\}.
\]
We call $ \mathcal{H}_I $ a closed vertical strip if $I$ is a finite closed interval.

With the above notation, we establish the convergence and continuity properties of the Flicker-Asai integral on $ \mathcal{C}_\mu $, together with a uniform estimate under right translations, as stated in the following proposition.

\begin{prpl}
    \label{prop-right-translation}
    Let $ \mu\in\BR^n $.
    \begin{enumerate}
        \item The map 
        \begin{equation}
            \label{map-for-convergence-of-ASint}
            \mathcal{H}_{ ( -2 \min \mu, + \infty ) } \times \mathcal{C}_\mu \times \CS( F^n ) \to \BC, \qquad ( s, W, \phi ) \mapsto \oZ( s, W ,\phi )
        \end{equation}
        is well-defined by absolutely convergent integrals.
        \item The map is continuous, holomorphic in $s$, and linear in $W$ and $ \phi $.
        \item For every closed vertical strip $ \mathcal{V} \subseteq \mathcal{H}_{ ( -2 \min \mu, + \infty ) } $, there exist $ M( \mathcal{V}, \mu ) \geq 0 $ and continuous seminorms $ p_\mathcal{V} $ on $ \mathcal{C}_\mu $ and $ q_\mathcal{V} $ on $ \CS( F^n ) $ such that
        \[
            \oZ_{\mathrm{abs}}( s, h^{ -1 }.W, \phi ) \leq \|h\|_{ \mathrm{HC} }^{ M( \mathcal{V}, \mu ) }p_\mathcal{V}(W) q_\mathcal{V}( \phi )
        \]
        for all $ ( s, W, \phi ) \in \mathcal{V} \times \mathcal{C}_\mu \times \CS( F^n ) $ and $ h \in G_n $. Here, we write $ h^{ -1 }.W $ for the right translate of $ W $ by $ h^{ -1 } $: $ h^{ -1 }.W(g) = W( g h^{ -1 } ) $.
        \item The seminorm $ q_\mathcal{V} $ can be taken as
        \[
            q_\mathcal{V}( \phi ) = \sup_{ x \in F^n } ( 1 + \| x \|_F )^{ \ell( \mathcal{V}, \mu ) } | \phi(x) |
        \]
        for some $ \ell( \mathcal{V}, \mu ) > 0 $.
\end{enumerate}
\end{prpl}

\begin{rmkl}
    The absolute convergence and holomorphy of the integral in the case $ h = 1_n $ have been established in \cite[Lemma 3.3.1]{BP21}. We prove a stronger form of the vertical-strip estimate, together with a uniform estimate under right translations of $ W $. For general $ h \in G_n $, the estimate does not require $ h^{ -1 }.W $ to belong to $ \mathcal{C}_\mu $.
\end{rmkl}

\begin{proof}
    Let $ \mathcal{V} = \mathcal{H}_{ [ c, d ] } $ be a closed vertical strip contained in $ \mathcal{H}_{ ( -2 \min \mu, + \infty ) } $. Choose $ R, \ell > 0 $ sufficiently large so that
    \begin{equation}
        \label{choice-of-R&l}
        R > \max_{ 1 \le i < n } \mleft\{ \frac{ i d }{2} + \sum_{ j = 1 }^i | \mu |_j \mright\}, \quad \ell > nd + 2 \sum_{ i = 1 }^{n}| \mu |_i.
    \end{equation}
    The first set of conditions is empty when $n=1$. Define the following continuous seminorm on $\CS(F^n)$:
    \begin{equation}
        \label{seminorm-q}
        q_\mathcal{V} ( \phi ): =  \sup_{ x \in F^n } ( 1 + \| x \|_F )^\ell | \phi(x) |.
    \end{equation}
    Thus, (4) follows from (3). We first prove (1) and the estimate in (3) for $ h = 1_n $. Recall the definition of $ \mathcal{E}_{ \mu, R } $ in \eqref{E-mu-R}. For $ t \in [ c, d ] $, put
    \[
        I(t):=
        \int_{N_n^\sigma\backslash G_n^\sigma}
        \mathcal{E}_{\mu,R}(g)
        (1+\|e_ng\|_F)^{-\ell}
        |g|_F^t \od\!g.
    \]
    Using the Iwasawa decomposition of $G_n^\sigma$, write
    \[
        g=uak,\qquad u \in N_n^\sigma, \quad a = \operatorname{diag}( a_1, \dots, a_n ),
        \quad a_i \in F^\times,\quad k \in K_n^\sigma.
    \]
    Let $ \od^\times \! a $ denote the Haar measure on $ ( F^\times )^n $ given by the product of the measures $ | a_i |_F^{ -1 } \od\! a_i $  on $ F^\times $ and let $ \od \! k $ denote the Haar measure on $ K_n^\sigma $ with $\displaystyle \int_{ K_n^\sigma } \od \! k = 1 $. We rewrite the integral over $ N_n^\sigma \backslash G_n^\sigma $ as an integral over $ ( F^\times )^n \times K_n^\sigma $:
    \[
        \begin{aligned}
            I(t) = \  & c_n \int_{ K_n^\sigma } \int_{ (F^\times)^n } \mathcal{E}_{ \mu, R }( ak ) ( 1 + \| e_n a k \|_F )^{ -\ell } |a|_F^t \delta_{ B_n^\sigma }(a)^{-1} \od^\times \! a \od \! k \\
            = \ & c_n \int_{ ( F^\times )^n } \prod_{ i = 1 }^{ n - 1 } \mleft( 1 + \mleft| \frac{ a_i }{ a_{ i + 1 } } \mright|_F^2 \mright)^{ -R } \cdot \mleft( 1 + | a_n |_F \mright)^{ -\ell } \cdot \prod_{ i = 1 }^{n} | a_i |_F^{ t + 2 |\mu|_i } \od^\times \! a.
        \end{aligned}
    \]
    Here, $ B_n $ denotes the upper triangular Borel subgroup of $ G_n $ and $ c_n > 0 $ is a constant. Making the change of variables
    \[
        a_i \mapsto b_i b_{ i + 1 } \cdots b_n, \qquad 1 \leq i\leq n,
    \]
    which preserves the product multiplicative measure, we obtain
    \[
        \begin{aligned}
            I(t) = \  & c_n \int_{ ( F^\times )^n } \prod_{ i = 1 }^{ n - 1 } \mleft( ( 1 + | b_i |_F^2 )^{ -R }  \prod_{ j = i }^n | b_j |_F^{ t + 2|\mu|_i } \mright) \cdot ( 1 + | b_n |_F )^{ -\ell } | b_n |_F^{ t + 2| \mu |_n } \od^\times \! b \\
            = \ & c_n \prod_{ i = 1 }^{ n - 1 } \int_{ F^\times } ( 1 + | b_i |_F^2 )^{ -R } | b_i |_F^{ it + 2 \sum_{ j = 1 }^{ i } | \mu |_j } \od^\times \! b_i \\
            \cdot  & \int_{ F^\times } ( 1 + | b_n |_F )^{ -\ell } | b_n |_F^{ nt + 2 \sum_{ j = 1 }^{n} | \mu |_j } \od^\times \! b_n.
        \end{aligned}
    \]
    Since $ | \mu |_i \ge \min \mu $, we have
    \[
        it + 2 \sum_{ j = 1 }^i | \mu |_j \ge i ( c + 2 \min \mu ) > 0.
    \]
    Together with \eqref{choice-of-R&l}, this shows that all the above one-dimensional integrals converge. Moreover, for $ t \in [ c, d ] $, we have $ |g|_F^t \leq |g|_F^c + |g|_F^d $. Consequently, $ I(t) $ is uniformly bounded for $ t \in [ c, d ] $:
    \[
        I(t) \leq I(c) + I(d) =: I_\mathcal{V} < \infty.
    \]
    It follows from the definition \eqref{seminorm-p} of $ p_R $ and the definition \eqref{seminorm-q} of $ q_\mathcal{V} $ that
    \[
        \begin{aligned}
            & \oZ_{ \mathrm{abs} }( s, W, \phi )\\
            = \ & \int_{ N_n^\sigma \backslash G_n^\sigma } \frac{ | W(g) | }{ \mathcal{E}_{ \mu, R } (g) } \cdot ( 1 + \| e_n g \|_F )^\ell | \phi( e_n g) | \cdot  \mathcal{E}_{ \mu, R }(g)( 1 + \| e_n g \|_F )^{ -\ell } |g|_F^{ \Re(s) } \od\! g \\
            \le \ & \sup_{ g \in G_n } \frac{ | W(g) | }{ \mathcal{E}_{ \mu, R } (g) } \cdot \sup_{ x \in F^n } ( 1 + \| x \|_F )^\ell | \phi(x) | \cdot I( \Re (s) )\\
            \le \ & I_\mathcal{V} p_R(W) q_\mathcal{V}(\phi),
        \end{aligned}
    \]
    for $s\in\mathcal{V}$. Thus the integral $ \oZ( s, W, \phi ) $ is absolutely convergent. Since $ \mathcal V $ was arbitrary, (1) follows. With
    \[
        p_\mathcal{V}:=I_\mathcal{V}p_R,
    \]
    the vertical-strip estimate holds when $h=1$.

    We now establish the estimate for general $ h\in G_n $. For subsets $ A, B \subseteq \{ 1, \dots, n \} $ with $ |A| = |B| = j $, let $ x_{ A, B } $ denote the $ j \times j $ submatrix of $x$ whose rows and columns are indexed by $A$ and $B$, respectively. Let
    \[
        \wedge^j x: = \mleft( \det x_{ A, B } \mright) \in E^{ \binom{n}{j} \times \binom{n}{j} }
    \]
    denote the matrix of all $j$-minors of $x$, with both its rows and columns arranged in lexicographic order. Let $ [j] $ denote the subset $ \{ n - j + 1, \dots, n \} $ and write $ e_{ [j] } \in E^{ \binom{n}{j} } $ for the standard basis row vector corresponding to $ [j] $. Put
    \[
        D_j(x): = \mleft\| e_{ [j] } \wedge^j x \mright\|_E, \quad D_0(x): = 1.
    \]
    For an Iwasawa decomposition $ x = uak $,
    \[
        D_j(x) = \| e_{ [j] } \wedge^j ( uak ) \|_E =  \mleft\| e_{ [j] } \mleft( \wedge^j u \mright) \mleft( \wedge^j a \mright) \mleft( \wedge^j k \mright) \mright\|_E = \mleft( \prod_{ i \in [j] } | a_i |_E \mright) D_j(k),
    \]
    where the second equality follows from the Cauchy-Binet formula, and the third follows from the direct computations
    \[
        e_{ [j] } \mleft( \wedge^j u \mright) = e_{ [j] }, \quad e_{ [j] } \mleft( \wedge^j a \mright) = \mleft( \prod_{ i \in [j] } a_i \mright) e_{ [j] }.
    \]
    Moreover, $ \wedge^i k \in K_{ \binom{n}{i} } $. Indeed, if $ E = \BC $, the unitarity of $k$ implies $ (\wedge^i k) \trans ( \wedge^i k^\sigma )
        = \wedge^i( k \trans k^\sigma )
        = 1_{ \binom{n}{i} }. $
    If $E$ is non-Archimedean, then both $ \wedge^i k $ and $ \wedge^i ( k^{-1} ) $ have entries in $ \mathcal{O}_E $, and their product is $ 1_{\binom{n}{i}} $. Therefore, $ D_j(k) = 1 $ and
    \[
        D_j(x) = \prod_{ i = n - j + 1 }^n | a_i |_E.
    \]

    The estimate for $ D_j \mleft( x h^{-1} \mright) $ relies on the following inequality:
    \begin{equation}
        \label{ineq-for-wedge}
        \mleft\| \wedge^j h \mright\|_E \le \| h \|_E^j, \qquad \text{for all } h \in G_n.
    \end{equation}
    In the Archimedean case, let $ \lambda_1, \dots \lambda_n $ denote the eigenvalues of $ h \trans h^\sigma $. Then the eigenvalues of $ \wedge^j \mleft( h \trans h^\sigma \mright) $ are $ \displaystyle \prod_{ i \in A } \lambda_i $, where $ A $ runs over all subsets of $ \{ 1, 2, \dots, n \} $ with $ |A| = j $. Therefore,
    \[
        \begin{aligned}
            \mleft\| \wedge^j h \mright\|_E = \  & \tr \mleft( \mleft( \wedge^j h \mright) \trans \mleft( \wedge^j h^\sigma \mright) \mright) = \tr \mleft( \wedge^j \mleft( h\trans h^\sigma \mright) \mright) = \sum_{ |A| = j } \prod_{ i \in A } \lambda_i\\
            \le \ & \mleft( \sum_{ i = 1 }^n \lambda_i \mright)^j = \mleft( \tr \mleft( h\trans h^\sigma \mright) \mright)^j = \| h \|_E^j,
        \end{aligned}
    \]
    where the inequality follows from the multinomial theorem and the positivity of the $ \lambda_i $. In the non-Archimedean case, we apply the ultrametric inequality for the non-Archimedean absolute value:
    \[
        | x_1 + x_2 + \cdots + x_m |_E \le \max_{ 1 \le i \le m } | x_i |_E, \quad x_1, \cdots, x_m \in E.
    \]
    Thus,
    \[
        \mleft\| \wedge^j h \mright\|_E = \max_{ |A| = j, |B| = j } \mleft| \det h_{ A, B } \mright|_E \le \max_{ |A| = j, |B| = j } \max_{ \omega \in \mathfrak{S}_j } \mleft| \prod_{ i = 1 }^j h_{ A(i), B( \omega(i) ) } \mright|_E \le \| h \|_E^j.
    \]
    Here, $ A(i) $ denotes the $ i $-th smallest element of $A$; $ B( \omega(i) ) $ is defined similarly. By the Cauchy-Schwarz inequality in the Archimedean case
    and the ultrametric inequality in the non-Archimedean case,
    we have
    \begin{equation}
        \label{semi-mult-ineq}
        \| AB \|_E \le \| A \|_E \| B \|_E
    \end{equation}
    for any matrices $A$, $B$ of compatible sizes.
    It follows from \eqref{ineq-for-wedge} that
    \[
        \begin{aligned}
            D_j \mleft( x h^{-1} \mright) = \mleft\| e_{ [j] } \mleft( \wedge^j x \mright) \mleft( \wedge^j h^{-1} \mright) \mright\|_E \le D_j(x) \mleft\| \wedge^j h^{-1} \mright\|_E \le D_j(x) \mleft\| h^{-1} \mright\|_E^j.
        \end{aligned}
    \]
    Applying the same argument to $xh^{-1}$ and $h$, we obtain
    \[
        D_j(x) \leq D_j ( x h^{-1} ) \| h \|_E^j.
    \]
    Consequently,
    \[
        \| h \|_E^{-j} \le \frac{ D_j ( xh^{-1} ) } { D_j(x) } \le \mleft\| h^{-1} \mright\|_E^j.
    \]
    Together with $ \| h \|_{ \mathrm{HC} } = \| h \|_E + \mleft\| h^{ -1 } \mright\|_E $, this gives
    \begin{equation}
        \label{estmt-Dxh}
        \| h \|_{ \mathrm{HC} }^{-j} \le \frac{ D_j ( x h^{-1} ) } { D_j(x) } \le \| h \|_{ \mathrm{HC} }^j.
    \end{equation}

    Apply the Iwasawa decomposition to $ x $ and $ x h^{-1} $:
    \[
        x = u a k, \qquad x h^{-1} = u' a' k',
    \]
    where $ a = \operatorname{diag} ( a_1, \dots, a_n ) $ and $ a' = \operatorname{diag}( a'_1, \dots, a'_n ) $. Recall that
    \[
        | a_i |_E = \frac{ D_{ n - i + 1 }(x) }{ D_{ n - i }(x) }, \quad | a'_i |_E = \frac{ D_{ n - i + 1 }( x h^{ -1 } ) }{ D_{ n - i }( x h^{-1} ) }.
    \]
    Applying \eqref{estmt-Dxh} with $ j = n - i + 1 $ and $ j = n - i $, respectively, we obtain
    \[
        \| h \|_{ \mathrm{HC} }^{ - ( 2 ( n - i ) + 1 ) } \le \frac{ | a'_i |_E }{ | a_i |_E } \le \| h \|_{ \mathrm{HC} }^{ 2 ( n - i ) + 1 }, \qquad 1 \le i \le n.
    \]
    In particular, for $1\leq i<n$,
    \[
        \mleft. \mleft| \frac{ a_i' }{ a_{ i + 1 }' } \mright|_E \middle/ \mleft| \frac{ a_i }{ a_{ i + 1 } } \mright|_E \mright. \ge \| h \|_{ \mathrm{HC} }^{ - 4 ( n - i ) }.
    \]
    Note that, by \eqref{semi-mult-ineq},
    \[
        \| h \|_{ \mathrm{HC} } \ge 2 \sqrt{ \| h \|_E \mleft\| h^{ -1 } \mright\|_E } \ge 2 \sqrt{ \| 1_n \|_E } \ge 1.
    \]
    It follows that
    \[
        1 + \mleft| \frac{ a'_i }{ a'_{ i + 1 } } \mright|_E \ge \| h \|_{ \mathrm{HC} }^{ - 4 ( n - i ) } \mleft( 1 + \mleft| \frac{ a_i }{ a_{ i + 1 } } \mright|_E \mright).
    \]
    Combining these inequalities with the definition \eqref{E-mu-R} of $ \mathcal{E}_{ \mu, R } $ , we obtain
    \[
        \mathcal{E}_{ \mu, R }( x h^{-1} ) \le \| h \|_{ \mathrm{HC} }^{ M( \mathcal{V}, \mu ) } \mathcal{E}_{ \mu, R }(x),
    \]
    where
    \[
        M( \mathcal{V}, \mu ) = \sum_{ i = 1 }^{n} ( 2( n - i ) + 1 ) \mleft| | \mu |_i + \rho_{ n, i } \mright| + 2 R n (n-1).
    \]
    By \eqref{seminorm-p}, we therefore have
    \[
        | W ( g h^{-1} ) | \le \frac{ \mleft| W \mleft( g h^{ -1 } \mright) \mright| }{ \mathcal{E}_{ \mu, R } \mleft( g h^{-1} \mright) } \cdot \mathcal{E}_{ \mu, R } \mleft( g h^{-1} \mright) \le  \| h \|_{ \mathrm{HC} }^{ M( \mathcal{V}, \mu ) } p_R(W) \mathcal{E}_{ \mu, R }(g).
    \]
    Consequently,
    \[
        \begin{aligned}
            \oZ_{ \mathrm{abs} } \mleft( s, h^{-1}.W, \phi \mright) & \leq \| h \|_{ \mathrm{HC} }^{ M( \mathcal{V}, \mu ) } p_R(W) \int_{ N_n^\sigma \backslash G_n^\sigma } \mathcal{E}_{ \mu, R }(g) | \phi( e_n g ) | |g|_F^{ \Re(s) } \od\!g \\
                                                      & \le \| h \|_{ \mathrm{HC} }^{ M( \mathcal{V}, \mu ) } p_R(W) q_\mathcal{V}(\phi) I( \Re (s) )                                                                               \\
                                                      & \le \| h \|_{ \mathrm{HC} }^{ M( \mathcal{V}, \mu ) } p_R(W) q_\mathcal{V}(\phi) I_{ \mathcal{V} }                                                                          \\
                                                      & = \|h\|_{ \mathrm{HC} }^{ M( \mathcal{V}, \mu ) } p_\mathcal{V}(W) q_\mathcal{V}(\phi).
        \end{aligned}
    \]
    The third inequality follows from the uniform bound $ I(t) \le I_{ \mathcal{V} } $ for $ t \in [ c, d ] $ established above. We obtain the estimate in (3).

    It remains to prove (2). Firstly, the linearity in $W$ and $ \phi $ follows directly from the definition of the integral. Fix a point $ ( s_0, W_0, \phi_0 ) \in \mathcal{H}_{ ( - 2 \min \mu, + \infty ) } \times \mathcal{C}_\mu \times \CS( F^n ) $, and choose a closed vertical strip
    $ \mathcal{V} = \mathcal{H}_{ [ c, d ] } $ containing a neighborhood of $ s_0 $. By the estimate established above for $ h = 1 $, we have
    \[
        | \oZ( s, W, \phi ) | \le \oZ_{ \mathrm{abs} }( s, W, \phi ) \le p_{ \mathcal{V} }(W)q_{ \mathcal{V} }(\phi), \qquad s \in \mathcal{V}.
    \]
    By the linearity of the integral, we obtain
    \[
        \begin{aligned}
            & \mleft| \oZ( s, W, \phi ) - \oZ( s_0, W_0, \phi_0 ) \mright|\\
            \le \  & | \oZ ( s , W - W_0 , \phi ) | + | \oZ( s, W_0, \phi - \phi_0 ) | + | \oZ( s, W_0, \phi_0 ) - \oZ( s_0, W_0, \phi_0 ) |\\
            \le \ & p_{ \mathcal{V} }( W - W_0 ) q_{ \mathcal{V} }( \phi ) + p_{ \mathcal{V} }( W_0 ) q_{ \mathcal{V} }( \phi - \phi_0 ) + \mleft| \oZ( s, W_0, \phi_0 ) - \oZ( s_0, W_0, \phi_0 ) \mright|.
        \end{aligned}
    \]
    The first two terms tend to zero as $ ( W, \phi ) $ tends to $ ( W_0, \phi_0 ) $, since $ p_{ \mathcal{V} } $ and
    $ q_{ \mathcal{V} } $ are continuous seminorms. For fixed $ W_0 $ and $ \phi_0 $, the integrand defining $ \oZ( s, W_0, \phi_0 ) $ is dominated on $ \mathcal{V} $ by $ | W_0(g) \phi_0( e_n g ) | \mleft( |g|_F^c + |g|_F^d \mright) $, which is integrable by the estimate for $ h = 1 $. Hence, by the dominated convergence theorem,
    \[
        \oZ( s, W_0, \phi_0 ) \to \oZ( s_0, W_0, \phi_0 ), \qquad \text{as } s \to s_0.
    \]
    This proves the continuity of $ \oZ $.

    For fixed $ W \in \mathcal{C}_\mu $ and $ \phi \in \CS( F^n ) $, the integrand defining $ \oZ( s, W, \phi ) $ is entire in $s$. Moreover, on every closed vertical strip contained in $ \mathcal{H}_{ ( -2 \min \mu, + \infty ) } $, it admits an integrable majorant independent of $s$. Hence \cite[Lemma 2.3(2)]{JLS26} applies, and $ \oZ( s, W, \phi ) $ is holomorphic in $s$. The standard analytic results underlying this lemma can be found in \cite[Theorem 2.27]{F99} and \cite[Theorems 1.34 and 10.17]{R87}.
\end{proof}

We now extend the estimate
of Proposition \ref{prop-right-translation} to the
Whittaker functions arising from normalized induced
representations.

\begin{corl}
    \label{cor-right-trans-bound}
    Let $ \chi = ( \chi_1, \dots, \chi_n ) \in \mleft( \widehat{ E^\times } \mright)^n $ be a tuple
    of smooth characters, and let $ W_f \in \mathcal{W}( I( \chi ), \psi_n ) $ be the Whittaker function associated with $ f \in I( \chi ) $. For every closed vertical strip $ \mathcal{V} \subseteq \mathcal{H}_{ \mleft( -2 \min \Re( \chi ), +\infty \mright) } $, there exist $ M( \mathcal{V}, \chi ) \geq 0 $ and continuous seminorms $ p_{\mathcal{V}} $ on $ \mathcal{W}( I( \chi ), \psi_n ) $ and $ q_{\mathcal{V}} $ on $ \CS( F^n ) $ such that
    \[
        \oZ_{\mathrm{abs}} \mleft( s, h^{ -1 }.W_f, \phi \mright) \le \| h \|_{ \mathrm{HC} }^{ M( \mathcal{V}, \chi ) } p_{ \mathcal{V} }( W_f ) q_{ \mathcal{V} }( \phi ),
    \]
    for all $ s \in \mathcal{V} $, $ f \in I( \chi ) $, $ \phi \in \CS( F^n ) $ and $ h \in G_n $. Moreover, the seminorm $ q_\mathcal{V} $ can be taken as
        \[
            q_\mathcal{V}( \phi ) = \sup_{ x \in F^n } ( 1 + \| x \|_F )^{ \ell( \mathcal{V}, \chi ) } | \phi(x) |,
        \]
        for some $ \ell( \mathcal{V}, \chi ) > 0 $.
\end{corl}

\begin{proof}
    For $\varepsilon > 0$, put
    \[
        \mu_\varepsilon = |\Re(\chi)| - \varepsilon\rho_n.
    \]
    Since
    \[
        \rho_n
        = \sum_{i=1}^{n-1}
        \frac{i(n-i)}{2}\epsilon_i,
    \]
    we have $ | \Re( \chi ) | \prec \mu_\varepsilon $. By \cite[Proposition 2.6.1(i)]{BP21},
    \[
        \mathcal{W}(I(\chi),\psi_n)
        \hookrightarrow \mathcal{C}_{\mu_\varepsilon}
    \]
    continuously. Let $ \mathcal{V} = \mathcal{H}_{ [ c, d ] } $. Since
    \[
        \min \mu_\varepsilon = \min \Re( \chi ) - \frac{ n - 1 }{2} \varepsilon,
    \]
    we may choose $ \varepsilon > 0 $ sufficiently small such that $ c > -2 \min \mu_\varepsilon $. The assertion now follows from Proposition~\ref{prop-right-translation}
    and the continuity of the above inclusion.
\end{proof}

\subsection{Godement sections}

We use the standard construction of Godement sections; see \cite[Section 7.2]{J09} for the Archimedean case. We equip $ G_n $ with the Haar measure
\[
    \od \! g = |g|_E^{ -n } \prod_{ i, j = 1 }^n \od \! g_{ ij }, \qquad g = ( g_{ ij } )_{ n \times n } \in G_n,
\]
where each $ \od \! g_{ ij } $ is the self-dual Haar measure on $ E $ with respect to $ \psi $, as specified in Proposition \ref{prop-self-dual}. Let $ \chi =( \chi_1, \chi_2, \dots, \chi_n ) \in \mleft( \widehat{ E^\times } \mright)^n $ and $ \chi' = ( \chi_1, \dots, \chi_{n}, \chi_{n+1} ) \in \mleft( \widehat{ E^\times } \mright)^{ n + 1 } $. For $ f \in I( \chi ) $ and $ \Phi \in \CS \mleft( E^{ n\times( n + 1 ) } \mright) $, set
    \begin{equation}
        \label{def-godement}
        \mathrm{g}_{ \Phi, f, \chi' }^+ ( g' ) = \chi_{ n + 1 } ( g' ) | g' |_E^{ n / 2 } \int_{ G_n } \Phi \mleft( [ g, 0 ] g' \mright) f \mleft( g^{ -1 } \mright) \chi_{ n + 1 }( g ) | g |_E^{ ( n + 1 ) / 2 } \od \! g,
    \end{equation}
where $ g' \in G_{ n + 1 } $ and $ [ g, 0 ] \in E^{ n \times ( n + 1 ) } $. If the defining integral converges absolutely, then $ \mathrm{g}_{ \Phi, f, \chi' }^+ \in I( \chi' ) $. Let 
\[
    \mathcal{Y}_n: = \mleft\{ \mleft. Y \in E^{ n \times ( n + 1 ) }  \,\mright|\, \rank(Y) = n \mright\}.
\]
As in \cite[Section 7.2]{J09}, the groups $ G_{ n + 1 } $ and $ G_n $ act on $ \CS \mleft( E^{ n \times ( n + 1 ) } \mright) $ by the left action of $ G_{ n + 1 } $ and the right action of $ G_n $:
\[
    g'. \Phi. g(Y): = \Phi( g Y g' ), \quad g' \in G_{ n + 1 }, g \in G_n, Y \in E^{ n \times ( n + 1 ) }.
\]
These actions preserve the subspace $ C_c^\infty ( \mathcal{Y}_n ) $. 

The following proposition is the form of \cite[Proposition 5.1]{JLS26} needed in our induction argument. It follows from \cite[Propositions 7.1 and 7.2]{J09} in the Archimedean case, and from an analogous argument in the non-Archimedean case.

\begin{prpl}
    \label{prop-godement}
    \begin{enumerate}
        \item If either $ \Re( \chi_{ n + 1 } ) > \max \Re( \chi ) - 1 $ or $ \Phi \in C_c^\infty( \mathcal{Y}_n ) $, then \eqref{def-godement} converges absolutely. In this case, if $ f' = \mathrm{g}^+_{ \Phi, f, \chi' } \in I( \chi' ) $, then for every $ g' \in  G_{ n + 1 } $, the corresponding Whittaker function is given by
        \begin{equation}
            \label{ind-godement}
            \begin{aligned}
                W_{ f' }( g' ) = \ & \chi_{ n + 1 }( g' ) | g' |_E^{ n / 2 } \\
                \ & \int_{ G_n } \int_{ E^n } \Phi \mleft( g \mleft[ 1_n, \trans \beta \mright] g' \mright) \overline{ \psi } \mleft( e_n \trans \beta \mright) W_f \mleft( g^{-1} \mright) \chi_{ n + 1 }(g) |g|_E^{ ( n + 1 ) / 2 } \od \! \beta \od \! g,
            \end{aligned}
        \end{equation}
        where the integral over $ E^n $ is taken first, and the resulting integral over $ G_n $ converges absolutely.
        \item The space $ I ( \chi' ) $ is spanned by the functions $ \mathrm{g}^+_{ \Phi, f, \chi' } $ with $ f \in I( \chi ) $ and $ \Phi \in C_c^\infty ( \mathcal{Y}_n ) $.
    \end{enumerate}
\end{prpl}

\subsection{\texorpdfstring{$ \oZ $}{Z}-side}

For each positive integer $m$, define subgroups $ L_m $ and $ U_m $ of $ G_m $ by
    \[
        L_m: = \Set{
        \begin{bmatrix}
            1_{ m - 1 } & \\
            \alpha & \lambda
        \end{bmatrix}
        | \lambda \in E^\times, \alpha \in E^{ m - 1 } }, \quad
        U_m: = \Set{ 
        \begin{bmatrix}
            1_{ m - 1 } & \trans \beta\\
            & 1
        \end{bmatrix}
        | \beta \in E^{ m - 1 } }.
    \]
We denote by $ L_m^\sigma $ (resp. $ U_m^\sigma $) the groups $ L_m \cap G_m^\sigma $ (resp. $ U_m \cap G_m^\sigma $). We equip $ L_{ n + 1 }^\sigma $ with the right Haar measure
\[
    \od \! l = \od \! \alpha\, \od^\times \! \lambda = | \lambda |_F^{ -1 } \od \! \alpha \od \! \lambda, \qquad l =
    \begin{bmatrix}
        1_n & \\
        \alpha & \lambda
    \end{bmatrix}
    \in L_{ n + 1 }^\sigma.
\]
For each $ g \in G_n $, put
    \[
        g^+:=\begin{bmatrix}
            g\\
            &1
        \end{bmatrix}\in G_{n+1}.
    \]
The multiplication map
    \[
        U_{ n + 1 }^\sigma \times G_n^\sigma \times L_{ n + 1 }^\sigma \to G_{ n + 1 }^\sigma, \qquad ( u, g, l ) \mapsto u g^+l
    \]
is an embedding with open dense image.

By Part (2) of Proposition \ref{prop-godement} and the linearity of the Flicker-Asai integral, it suffices to consider $ f' = \mathrm{g}^+_{\Phi,f,\chi'} $ with $ f \in I( \chi ) $ and
$ \Phi \in C_c^\infty( \mathcal{Y}_n ) $. For $ ( s, \chi ) \in \Omega^n $ and $ \Re( \chi_{ n + 1 } ) > \min \Re( \chi ) $, $ \Re(s) > -2 \min \Re( \chi' ) $ holds. Therefore, by \eqref{ASint} and Fubini's theorem, we have, for each $ \phi \in \CS( F^{ n + 1 } ) $,
\begin{equation}
    \label{ind-zeta-int}
    \begin{aligned}
        \oZ \mleft( s, W_{ f' }, \phi \mright) =& \int_{ N_{ n + 1 }^\sigma \backslash G_{ n + 1 }^\sigma } W_{ f' }(g) \phi( e_{ n + 1 } g ) |g|_F^s \od \! g\\
        =& \int_{ L_{ n + 1 }^\sigma } \int_{ N_n^\sigma \backslash G_n^\sigma } W_{ f' }( g^+ l ) \phi( e_{ n + 1 } l ) |g|_F^{ s - 1 } |l|_F^s \od \! g \od \! l.
\end{aligned}
\end{equation}
Here we use the change of variables given by the multiplication map
\[
    N_{n}^\sigma \backslash G_{n}^\sigma \times L_{ n + 1 }^\sigma \to N_{ n + 1 }^\sigma \backslash G_{ n + 1 }^\sigma, \qquad ( N_n^\sigma g, l ) \mapsto N_{ n + 1 }^\sigma g^+ l,
\]
which is an embedding with open dense image. The corresponding open-cell formula is
\[
    \od \! g' = |g|_F^{ -1 } \od \! g \od \! l.
\]
By Part (1) of Proposition $ \ref{prop-godement} $, we have
\[
    \begin{aligned}
        W_{ f' } \mleft( g^+ l \mright) =& \chi_{ n + 1 } \mleft( g^+ l \mright) \mleft| g^+ l \mright|_{E}^{ n / 2 }\\
        & \int_{ G_n } \int_{ E^n } \Phi \mleft( h \mleft[ 1_n, \trans \beta \mright] g^+ l \mright) \overline{ \psi } \mleft( e_n \trans \beta \mright) W_f\mleft( h^{ -1 } \mright) \chi_{ n + 1 }(h) |h|_E^{ ( n + 1 ) / 2 } \od \! \beta \od \! h.
    \end{aligned}
\]
For $ h \in G_n $ and $ g' \in G_{ n + 1 } $, we introduce a function $ \Phi_{ h, g' } \in \CS( E^n ) $ by
\[
    \Phi_{ h, g' }(x): = \Phi \mleft( h \mleft[ 1_n, \trans x \mright] g' \mright), \qquad x \in E^n.
\]
By the changes of variables $ h \mapsto h g^{ -1 } $ and $ \beta \mapsto \beta \trans g $, we have
\[
    \begin{aligned}
        & W_{ f' } \mleft( g^+ l \mright)\\
        = \ & \chi_{ n + 1 }(g) \chi_{ n + 1 }(l) |g|_E^{ n / 2 } |l|_E^{ n / 2 }\\
        & \int_{ G_n } \mleft( \int_{ E^n } \Phi \mleft( h g^{ -1 } \mleft[ 1_n, g \trans \beta \mright] g^+ l \mright) \overline{\psi} \mleft( e_n g \trans \beta \mright) \od \! \beta \mright)\\
        & W_f \mleft( g h^{ -1 } \mright) \chi_{ n + 1 } \mleft( h g^{ -1 } \mright) | h g^{ -1 } |_E^{ ( n + 1 ) / 2 } |g|_E \od \! h\\
        = \ & |g|_E^{ 1 / 2 } \chi_{ n + 1 }(l) |l|_E^{ n / 2 }\\
        & \int_{ G_n } \mleft( \int_{ E^n } \Phi \mleft( h \mleft[ 1_n, \trans \beta \mright] l \mright) \overline{ \psi } \mleft( e_n g \trans \beta \mright) \od \! \beta \mright) W_f \mleft( g h^{ -1 } \mright) \chi_{ n + 1 }(h) |h|_E^{ ( n + 1 ) / 2 } \od \! h\\
        =\ & |g|_E^{ 1 / 2 } \chi_{ n + 1 }(l) |l|_E^{ n / 2 } \int_{ G_n } \CF_{ \overline{\psi} } \mleft( \Phi_{ h, l } \mright)( e_n g ) W_{ h^{ -1 }. f }(g) \chi_{ n + 1 }(h) |h|_E^{ ( n + 1 ) / 2 } \od \! h.
    \end{aligned}
\]
Substituting the above expression for $ W_{f'}( g^+l ) $ into $ ( \ref{ind-zeta-int} ) $, we get
\begin{equation}
    \label{zeta-before-fubini}
    \begin{aligned}
        \oZ \mleft( s, W_{ f' }, \phi \mright) =& \int_{ L_{ n + 1 }^\sigma }  \chi_{ n + 1 }(l) |l|_F^{ n + s } \phi( e_{ n + 1 } l ) \int_{ N_n^\sigma \backslash G_n^\sigma } \int_{ G_n } \chi_{ n + 1 }(h) |h|_E^{ ( n + 1 ) / 2 }\\
        & W_{ h^{-1}.f }(g) \CF_{ \overline{ \psi } } \mleft( \Phi_{ h, l } \mright) ( e_ng ) |g|_F^s \od \! h \od \! g \od \! l.
    \end{aligned}
\end{equation}
The following lemma gives the absolute convergence of the integral on the right-hand side of \eqref{zeta-before-fubini}. Combining the convergence condition for \eqref{ind-zeta-int} with Fubini's theorem and Lemma \ref{lem-zeta-fubini}, we have
\begin{equation}
    \label{zetaside}
    \begin{aligned}
        \oZ \mleft( s, W_{ f' }, \phi \mright) =& \int_{ L_{ n + 1 }^\sigma }  \chi_{ n + 1 }(l) |l|_F^{ n + s } \phi( e_{ n + 1 } l ) \int_{ G_n } \chi_{ n + 1 }(h) |h|_E^{ ( n + 1 ) / 2 }\\
        & \oZ \mleft( s, W_{ h^{ -1 }.f }, \mleft. \CF_{ \overline\psi } \mleft( \Phi_{ h, l } \mright) \mright|_{ F^n } \mright) \od \! h \od \! l
    \end{aligned}
\end{equation}
for $ ( s, \chi ) \in \Omega^n $ and sufficiently large $ \Re( \chi_{ n + 1 } ) $.
\begin{lem}
    \label{lem-zeta-fubini}
    There exists a constant $ C > 0 $, depending only on $ n $, $ s $ and $ \chi $, such that the integral \eqref{zeta-before-fubini} converges absolutely whenever $ ( s, \chi ) \in \Omega^n $ and $ \Re( \chi_{ n + 1 } ) > C $.
\end{lem}

Before providing a proof, we give a uniform upper bound, as $ \delta $ varies over a compact subset $ \Delta \subseteq G_{ n + 1 }^\sigma $, for the integral $ \displaystyle \oZ_{ \mathrm{abs} } \mleft( s, W_{ h^{ -1 }.f }, \mleft. \CF_{ \overline\psi } \mleft( \Phi_{ h, \delta } \mright) \mright|_{ F^n } \mright) $.

\begin{lem}
    \label{Zeta-bound-cpt}
    We retain the notation of Corollary \ref{cor-right-trans-bound}. Let $ \Delta \subseteq G_{ n + 1 }^\sigma $ be a compact subset and let $ \Phi \in \CS \mleft( E^{ n \times ( n + 1 ) } \mright) $. Then, for any $ \ell > 0 $, there exists $ C( \chi, \mathcal{V}, \Delta, \ell, \Phi ) > 0 $ such that
    \[
        \begin{aligned}
            \oZ_{ \mathrm{abs} } \mleft( s, W_{ h^{ -1 }.f }, \mleft. \CF_{ \overline\psi } \mleft( \Phi_{ h, \delta } \mright) \mright|_{ F^n } \mright) \le \ & C( \chi, \mathcal{V}, \Delta, \ell, \Phi ) p_\mathcal{V}( W_f ) \\
            \cdot & | h |_E^{ -1 } \| h \|_{ \mathrm{HC} }^{ M( \mathcal{V}, \chi ) } ( 1 + \| h \|_E )^{ \ell( \mathcal{V}, \chi ) / 2 - \ell }
        \end{aligned}  
    \]
    for all $ s \in \mathcal{V} $, $ h \in G_n $, $ f \in I( \chi ) $, and $ \delta \in \Delta $.
\end{lem}

\begin{proof}
    By Corollary \ref{cor-right-trans-bound}, there exist $ M( \mathcal{V}, \chi ) \ge 0 $ and $ \ell( \mathcal{V}, \chi ) \ge 0 $ such that
    \begin{equation}
        \label{use-of-Z-bound}
        \oZ_{ \mathrm{abs} } \mleft( s, W_{ h^{ -1 }.f }, \mleft. \CF_{ \overline\psi } \mleft( \Phi_{ h, \delta } \mright) \mright|_{ F^n } \mright) \le \| h \|_{ \mathrm{HC} }^{ M( \mathcal{V}, \chi ) } p_\mathcal{V}( W_f ) \sup_{ x \in F^n }( 1 + \| x \|_F )^{ \ell( \mathcal{V}, \chi ) } \mleft| \CF_{ \overline\psi } \mleft( \Phi_{ h, \delta } \mright)(x) \mright|.
    \end{equation}
    Consider the family $ \{ \delta.\Phi \}_{ \delta \in \Delta } \subseteq \CS \mleft( E^{ n \times ( n + 1 ) } \mright)$ where $ \Delta \subseteq G_{ n + 1 }^\sigma $ is a compact subset. It is a bounded family, since the map 
    \[
        G_{ n + 1 }^\sigma \to \CS \mleft( E^{ n \times ( n + 1 ) } \mright), \qquad g \mapsto g.\Phi 
    \]
    is continuous with respect to the locally convex topology on $ \CS \mleft( E^{ n \times ( n + 1 ) } \mright) $. The partial Fourier transform preserves bounded subsets of Schwartz spaces. Consequently, for every $ \ell_1, \ell_2 > 0 $, there exists $ \widetilde{C}_{ \ell_1, \ell_2, \Delta, \Phi } > 0 $ such that for all $ \delta \in \Delta $, $ h \in G_n $, and $ x \in E^n $,
    \[
        \begin{aligned}
            \mleft| \CF_{ \overline{ \psi } } \mleft( \delta.\Phi \mleft( \mleft[ h, { \, {}^\mathsf T }( \cdot ) \mright] \mright) \mright)( x ) \mright| \le \widetilde{C}_{ \ell_1, \ell_2, \Delta, \Phi } ( 1 + \| h \|_E )^{ -\ell_1 } ( 1 + \| x \|_E )^{ -\ell_2 }.
        \end{aligned}
    \]
    For $ x \in F^n $, changing variables in the Fourier integral and applying the preceding estimate, we obtain
    \begin{equation}
        \label{Fourier-bound}
        \begin{aligned}
            \mleft| \CF_{ \overline\psi } \mleft( \Phi_{ h, \delta } \mright)(x) \mright| = \ & | h |_E^{ -1 } \mleft| \int_{ E^n } \Phi \mleft( \mleft[ h, { \, {}^\mathsf T } y \mright] \delta \mright) \overline{ \psi } \mleft( x h^{ -1 } { \, {}^\mathsf T } y \mright) \od \! y \mright|\\
            = \ & | h |_E^{ -1 } \mleft| \CF_{ \overline{ \psi } } \mleft( \delta.\Phi \mleft( \mleft[ h, { \, {}^\mathsf T }( \cdot ) \mright] \mright) \mright)( xh^{ -1 } ) \mright|\\
            \le \ & \widetilde{C}_{ \ell_1, \ell_2, \Delta, \Phi } | h |_E^{ -1 } ( 1 + \| h \|_E )^{ -\ell_1 } \mleft( 1 + \mleft\| xh^{ -1 } \mright\|_E \mright)^{ -\ell_2 }\\
            \le \ & \widetilde{C}_{ \ell_1, \ell_2, \Delta, \Phi } | h |_E^{ -1 } ( 1 + \| h \|_E )^{ \ell_2 - \ell_1 } ( 1 + \| x \|_F )^{ -2\ell_2 }.
        \end{aligned}
    \end{equation}
    The last inequality holds because
    \[
        ( 1 + \| h \|_E ) \mleft( 1 + \mleft\| xh^{ -1 } \mright\|_E \mright) \ge \mleft( 1 + \sqrt{ \| h \|_E \mleft\| xh^{ -1 } \mright\|_E } \mright)^2 \ge ( 1 + \| x \|_F )^2. 
    \]
    Take $ \ell_2 = \displaystyle \frac{1}{2} \ell( \mathcal{V}, \chi ) $ in \eqref{Fourier-bound} and then substitute it into \eqref{use-of-Z-bound}. It follows that
    \[
        \begin{aligned}
            \oZ_{ \mathrm{abs} } \mleft( s, W_{ h^{ -1 }.f }, \mleft. \CF_{ \overline\psi } \mleft( \Phi_{ h, \delta } \mright) \mright|_{ F^n } \mright) \le \ & \widetilde{C}_{ \ell_1, \ell( \mathcal{V}, \chi ) / 2, \Delta, \Phi } \cdot p_\mathcal{V}( W_f )\\ 
            \cdot & | h |_E^{ -1 } \| h \|_{ \mathrm{HC} }^{ M( \mathcal{V}, \chi ) } ( 1 + \| h \|_E )^{ \ell( \mathcal{V}, \chi ) / 2 - \ell_1 }.
        \end{aligned}
    \]
    Setting $ \ell = \ell_1 $ and $ C( \chi, \mathcal{V}, \Delta, \ell, \Phi ) = \widetilde{C}_{ \ell_1, \ell( \mathcal{V}, \chi ) / 2, \Delta, \Phi } $ completes the proof.
\end{proof}

\begin{proof}[Proof of Lemma \ref{lem-zeta-fubini}]
    We prove the lemma by showing that \eqref{zeta-before-fubini} converges absolutely when $ s $ lies in any closed vertical strip $ \mathcal{V} \subseteq \mathcal{H}_{ ( -2 \min \Re( \chi ) , +\infty ) } $. Regard $ \Phi $ as an element of $ \mathcal S ( E^{ n \times ( n + 1 ) } ) $ by zero extension. Let $ \oZ_{ \mathrm{abs}' } $ denote the absolute-value integral corresponding to \eqref{zeta-before-fubini}. Then, by Tonelli's theorem, we may interchange the integrals over $ G_n $ and $ N_n^\sigma \backslash G_n^\sigma $:
    \[
        \begin{aligned}
            \oZ_{ \mathrm{abs}' } =& \int_{ L_{ n + 1 }^\sigma } |l|_F^{ n + \Re(s) + 2\Re( \chi_{ n + 1 } ) } | \phi( e_{ n + 1 } l ) | \int_{ N_n^\sigma \backslash G_n^\sigma } \int_{ G_n } |h|_E^{ ( n + 1 ) / 2 + \Re( \chi_{ n + 1 } ) }\\
            & \mleft| W_{ h^{-1}.f }(g) \mright| \mleft| \CF_{ \overline{ \psi } } \mleft( \Phi_{ h, l } \mright) ( e_ng ) \mright| |g|_F^{ \Re(s) } \od \! h \od \! g \od \! l\\
            =& \int_{ L_{ n + 1 }^\sigma } |l|_F^{ n + \Re(s) + 2\Re( \chi_{ n + 1 } ) } | \phi( e_{ n + 1 } l ) | \int_{ G_n } |h|_E^{ ( n + 1 ) / 2 + \Re( \chi_{ n + 1 } ) }\\
            &\oZ_{ \mathrm{abs} } \mleft( s, W_{ h^{ -1 }.f }, \mleft. \CF_{ \overline{ \psi } } \mleft( \Phi_{ h, l } \mright) \mright|_{ F^n } \mright) \od \! h \od \! l.
        \end{aligned}
    \]
    We estimate this integral by computing its outermost integral over $ F^n \times F^\times $. Write
    \begin{equation}
        \label{Zabs-overFF}
        \begin{aligned}
            \oZ_{ \mathrm{abs}' } =& \int_{ F^n } \int_{ F^\times } |\lambda|_F^{ n + \Re(s) + 2\Re( \chi_{ n + 1 } ) } | \phi( \alpha, \lambda ) | \int_{ G_n } |h|_E^{ ( n + 1 ) / 2 + \Re( \chi_{ n + 1 } ) }\\
            &\oZ_{ \mathrm{abs} } \mleft( s, W_{ h^{ -1 }.f }, \mleft. \CF_{ \overline{ \psi } } \mleft( \Phi_{ h, l } \mright) \mright|_{ F^n } \mright) \od \! h \od^\times \! \lambda \od \! \alpha.
        \end{aligned}
    \end{equation}
    Put $ l( \alpha ) = 
        \begin{bmatrix}
            1_n & \\
            \alpha & 1 
        \end{bmatrix} 
    $. Making the change of variables $ \alpha \mapsto \lambda \alpha $, we obtain
    \[
        \begin{aligned}
            \mleft. \CF_{ \overline{ \psi } } \mleft( \Phi_{ h, l } \mright) \mright|_{ F^n } \mapsto & \int_{ E^n } \Phi \mleft( h \mleft[ 1_n, \trans y \mright]
            \begin{bmatrix}
                1_n & \\
                \lambda \alpha & \lambda
            \end{bmatrix}
            \mright) \overline{ \psi } \mleft( x \trans y \mright) \od \! y \\
            = \ & | \lambda |_F^{ -2 n } \int_{ E^n } \Phi_{ h, l( \alpha ) } ( y ) \overline{ \psi } \mleft( \lambda^{ -1 } x \trans y \mright) \od \! y\\
            = \ & | \lambda |_F^{ -2 n } \lambda^{ -1 } \circ \mleft( \mleft. \CF_{ \overline{ \psi } } \mleft( \Phi_{ h, l( \alpha ) } \mright) \mright|_{ F^n } \mright).
        \end{aligned}
    \]
    Here, for each $ t \in F^\times $ and $ \Phi' \in \CS( F^n ) $, $ t \circ \Phi' \in \CS( F^n ) $ is defined by $ ( t \circ \Phi' ) (x): = \Phi'( tx ) $, $ x \in F^n $. 
    By definition, 
    \begin{equation}
        \label{Zabs-lambda}
        \begin{aligned}
            & \oZ_{ \mathrm{abs} } \mleft( s, W_{ h^{ -1 }.f }, \lambda^{ -1 } \circ \mleft( \mleft. \CF_{ \overline{ \psi } } \mleft( \Phi_{ h, l( \alpha ) } \mright) \mright|_{ F^n } \mright) \mright)\\
            = \ & \int_{ N_n^\sigma \backslash G_n^\sigma } \mleft| W_{ h^{ -1 }. f }(g) \mright| \mleft| \CF_{ \overline{ \psi } } \mleft( \Phi_{ h, l( \alpha ) } \mright) \mleft( \lambda^{ -1 } e_n g \mright) \mright| |g|^{ \Re(s) }_F \od \! g\\
            = \ & | \lambda |_F^{ n \Re(s) + 2 \sum_{ i = 1 }^n \Re( \chi_i ) } \oZ_{ \mathrm{abs} } \mleft( s, W_{ h^{ -1 }.f }, \mleft. \CF_{ \overline{ \psi } } \mleft( \Phi_{ h, l( \alpha ) } \mright) \mright|_{ F^n } \mright).
        \end{aligned}
    \end{equation}
    Substituting \eqref{Zabs-lambda} into \eqref{Zabs-overFF} and collecting the exponents of $ | \lambda |_F $ now gives 
    \begin{equation}
        \label{Zabs'}
        \begin{aligned}
            \oZ_{ \mathrm{abs}' } =& \int_{ F^n } \mleft( \int_{ F^\times } |\lambda|_F^{ B( s, \chi' ) } | \phi( \lambda ( \alpha, 1 ) ) | \od^\times \! \lambda \mright) \\
            &\int_{ G_n } |h|_E^{ ( n + 1 ) / 2 + \Re( \chi_{ n + 1 } ) } \oZ_{ \mathrm{abs} } \mleft( s, W_{ h^{ -1 }.f }, \mleft. \CF_{ \overline{ \psi } } \mleft( \Phi_{ h, l( \alpha ) } \mright) \mright|_{ F^n } \mright) \od \! h \od \! \alpha,
        \end{aligned}
    \end{equation}
    where $ B( s, \chi' ) = \displaystyle ( n + 1 ) \Re(s) + 2 \sum_{ i = 1 }^n \Re( \chi_i ) + 2 \Re( \chi_{ n + 1 } ) $. Put
    \[
        \Theta( s, \chi' ): = \sup_{ \alpha' \in F^{ n + 1 }, \| \alpha' \|_F = 1 } \int_{ F^\times } |\lambda|_F^{ B( s, \chi' ) } \mleft| \phi \mleft( \lambda \alpha' \mright) \mright| \od^\times \! \lambda.
    \]
    Then $ \Theta( s, \chi' ) < \infty $ whenever $ B( s, \chi' ) > 0 $, equivalently, whenever
    \begin{equation}
        \label{lowerbound-chi(n+1)}
        \Re( \chi_{ n + 1 } ) > -\frac{ n + 1 }{2} \Re(s) - \sum_{ i = 1 }^n \Re( \chi_i ).
    \end{equation}
    For each $ \alpha \in F^n $, choose $ c_\alpha \in F^\times $ such that 
    \[
        | c_\alpha |_F = \| ( \alpha, 1 ) \|_F.
    \]
    For each fixed \(\alpha\in F^n\), the integral over \(F^\times\) in \eqref{Zabs'} satisfies the following estimate.
    \begin{equation}
        \label{upperbound-Zabs'}
        \begin{aligned}
            &\int_{ F^\times } |\lambda|_F^{ B( s, \chi' ) } | \phi( \lambda ( \alpha, 1 ) ) | \od^\times \! \lambda\\
            = \ & \| ( \alpha, 1 ) \|_F^{ - B( s, \chi' ) } \int_{ F^\times } |\lambda|_F^{ B( s, \chi' ) } \mleft| \phi \mleft( \lambda  c_\alpha^{ -1 } ( \alpha, 1 )  \mright) \mright| \od^\times \! \lambda\\
            \le \ & \max \{ \| \alpha \|_F, 1 \}^{ -B( s, \chi' ) } \Theta( s, \chi' ).
        \end{aligned}
    \end{equation}
    It is thus sufficient to consider the integral
    \begin{equation}
        \label{Zabs''}
        \begin{aligned}
            \oZ_{ \mathrm{abs}'' }: =& \int_{ F^n } \max \{ \| \alpha \|_F, 1 \}^{ -B( s, \chi' ) } \\
            &\int_{ G_n } |h|_E^{ ( n + 1 ) / 2 + \Re( \chi_{ n + 1 } ) } \oZ_{ \mathrm{abs} } \mleft( s, W_{ h^{ -1 }.f }, \mleft. \CF_{ \overline{ \psi } } \mleft( \Phi_{ h, l( \alpha ) } \mright) \mright|_{ F^n } \mright) \od \! h \od \! \alpha.
        \end{aligned}
    \end{equation}
    
    We use Lemma \ref{Zeta-bound-cpt} to estimate the inner integral of \eqref{Zabs''}. For each compact subset $ \Delta \subseteq G_{ n + 1 }^\sigma $ and for every $ \delta \in \Delta $, we obtain
    \begin{equation}
        \label{out-int-Zabs''}
        \begin{aligned}
            &\int_{ G_n } |h|_E^{ ( n + 1 ) / 2 + \Re( \chi_{ n + 1 } ) } \oZ_{ \mathrm{abs} } \mleft( s, W_{ h^{ -1 }.f }, \left. \CF_{ \overline{\psi} } \mleft( \Phi_{ h, \delta } \mright) \right|_{ F^n } \mright) \od \! h\\
            \le \ & C( \chi, \mathcal{V}, \Delta, \ell, \Phi ) p_\mathcal V( W_f ) \int_{ G_n } \| h \|_{ \mathrm{HC} }^{ M( \mathcal{V}, \chi ) } ( 1 + \| h \|_E )^{ \ell( \mathcal V, \chi ) / 2 - \ell } | h |_E^{ ( n - 1 ) / 2 + \Re( \chi_{ n + 1 } ) } \od \! h.
        \end{aligned}
    \end{equation}
    Since $ \od \! h = | h |_E^{ -n } \od\! X $, where $ \od \! X $ is the additive Haar measure on $ E^{ n \times n }$, the integral on the right-hand side of \eqref{out-int-Zabs''} equals
    \[
        \int_{G_n} \|h\|_{ \mathrm{HC} }^{ M ( \mathcal{V}, \chi ) } \cdot ( 1 + \|h\|_E )^{ \ell( \mathcal{V}, \chi ) / 2 -\ell } \cdot |h|_E^{ \Re( \chi_{ n + 1 } ) - ( n + 1 ) / 2 } \od \! X.
    \]
    Taking $ j = n - 1 $ in the inequality \eqref{ineq-for-wedge} gives
    \[
        \| h \|_{ \mathrm{HC} } \le \| h \|_E + |h|_E^{ -1 } \mleft\| \wedge^{ n - 1 } h \mright\|_E \le ( 1 + \| h \|_E )^n \mleft( 1 + |h|_E^{ -1 } \mright),
    \]
    and taking $ j = n $ gives
    \[
        | h |_E = \| \wedge^n h \|_E \le \| h \|_E^n \le ( 1 + \| h \|_E )^n.
    \]
    On the region where $ |h|_E \le 1 $, we have $ 1 + |h|_E^{ -1 } \le 2 |h|_E^{ -1 } $. Suppose that
    \begin{equation}
        \label{lowerbound-chi-(n+1)-2}
        \Re(\chi_{n+1})>M(\mathcal{V},\chi)+\frac{n+1}{2}.
    \end{equation}
    We have
    \[
        \begin{aligned}
            & \|h\|_{ \mathrm{HC} }^{ M ( \mathcal{V}, \chi ) } \cdot ( 1 + \|h\|_E )^{ \ell( \mathcal{V}, \chi ) / 2 -\ell } \cdot |h|_E^{ \Re( \chi_{ n + 1 } ) - ( n + 1 ) / 2 }\\
            \le \  & ( 1 + \| h \|_E )^{ n M ( \mathcal{V}, \chi ) } \mleft( 1 + |h|_E^{ -1 } \mright)^{ M ( \mathcal{V}, \chi ) } \cdot ( 1 + \|h\|_E )^{ \ell( \mathcal{V}, \chi ) / 2 -\ell } \cdot |h|_E^{ \Re( \chi_{ n + 1 } ) - ( n + 1 ) / 2 } \\
            \le \  & 2^{ M ( \mathcal{V}, \chi ) } \cdot ( 1 + \|h\|_E )^{ \ell( \mathcal{V}, \chi ) / 2 - \ell + n M( \mathcal{V}, \chi ) } \cdot |h|_E^{ \Re( \chi_{ n + 1 } ) - ( n + 1 ) / 2 - M( \mathcal{V}, \chi ) } \\
            \le \ & 2^{ M ( \mathcal{V}, \chi ) } \cdot ( 1 + \|h\|_E )^{ \ell( \mathcal{V}, \chi ) / 2 - \ell + n M( \mathcal{V}, \chi ) }.
        \end{aligned}
    \]
    If $ |h|_E \ge 1 $, then $ 1 + |h|_E^{ -1 } \le 2 $. Provided that $ \Re( \chi_{ n + 1 } ) > ( n + 1 ) / 2 $, we obtain an estimate
    \[
        \begin{aligned}
            & \|h\|_{ \mathrm{HC} }^{ M ( \mathcal{V}, \chi ) } \cdot ( 1 + \|h\|_E )^{ \ell( \mathcal{V}, \chi ) / 2 -\ell } \cdot |h|_E^{ \Re( \chi_{ n + 1 } ) - ( n + 1 ) / 2 }\\
            \le \ & ( 1 + \| h \|_E )^{ n M ( \mathcal{V}, \chi ) } \mleft( 1 + |h|_E^{ -1 } \mright)^{ M ( \mathcal{V}, \chi ) }\\
            \cdot & ( 1 + \|h\|_E )^{ \ell( \mathcal{V}, \chi ) / 2 -\ell } \cdot ( 1 + \| h \|_E )^{ n \Re( \chi_{ n + 1 } ) - n ( n + 1 ) / 2 }\\
            \le \ & 2^{ M ( \mathcal{V}, \chi ) } \cdot ( 1 + \|h\|_E )^{ n M ( \mathcal{V}, \chi ) + \ell( \mathcal{V}, \chi ) / 2 -\ell + n \Re( \chi_{ n + 1 } ) - n ( n + 1 ) / 2 }.
        \end{aligned}
    \]
    We see that in both cases, the integral is bounded by
    \[
        2^{ M( \mathcal{V}, \chi ) } \int_{ E^{ n \times n } } ( 1 + \| X \|_E )^{ n M ( \mathcal{V}, \chi ) + \ell( \mathcal{V}, \chi ) / 2 -\ell + n \Re( \chi_{ n + 1 } ) - n ( n + 1 ) / 2 } \od \! X,
    \]
    whenever \eqref{lowerbound-chi-(n+1)-2} holds. Since the volume of a ball of radius $r$ in $ E^{ n \times n } $ is $ O \mleft( r^{ n^2 } \mright) $, the last integral converges whenever
    \begin{equation}
        \label{ell}
        \ell > \frac{1}{2} \ell( \mathcal{V}, \chi ) + nM( \mathcal{V}, \chi ) + n\Re( \chi_{ n + 1 } ) + \frac{ n( n - 1 ) }{2}.
    \end{equation}
    Therefore, the integral on the right-hand side of \eqref{out-int-Zabs''} converges if both \eqref{lowerbound-chi-(n+1)-2} and \eqref{ell} are satisfied. For the sake of simplicity, we set $ \ell $ equal to the expression on the right-hand side of \eqref{ell} plus one and then denote the expression on the right-hand side of \eqref{out-int-Zabs''} by $ \Theta'( \chi', \mathcal{V}, \Delta, \Phi, f ) $. Define
    \[
        F_0^n = \Set{ \alpha \in F^n | \max_{ 1 \le i \le n } | \alpha_i |_F \le 1 }, \quad F_i^n = \Set{ \alpha \in F^n | {| \alpha_i |}_F = \max_{ 1 \le j \le n } | \alpha_j |_F \ge 1 }. 
    \]
    Let $ \oZ_{ \mathrm{abs}'', i } $, $ 0 \le i \le n $, denote the integral obtained by restricting the outermost integral of \eqref{Zabs''} to $ F_i^n $. Since the set $ \Delta_0 = \Set{ l( \alpha ) | \alpha \in F_0^n } $ is a compact subset of $ G_{ n + 1 }^\sigma $, we obtain
    \begin{equation}
        \label{upperbound-Zabs''0}
        \oZ_{ \mathrm{abs}'', 0 } \le \Theta'( \chi', \mathcal{V}, \Delta_0, \Phi, f ) \int_{ F_0^n } \max \{ \| \alpha \|_F, 1 \}^{ -B( s, \chi' ) } \od \! \alpha,
    \end{equation}
    which is finite when \eqref{lowerbound-chi-(n+1)-2} holds. For each $ \alpha \in F_i^n $, put
    \[
        \delta( \alpha ): = 
        \begin{bmatrix}
            1_{ i - 1 } & 0 & 0 & 0 \\
            0           & 0 & 0 & -1 \\
            0 & 0 & 1_{ n - i } & 0 \\
            \alpha_i^{ -1 }( \alpha_1, \dots, \alpha_{ i - 1 } ) & 1 & \alpha_i^{ -1 } ( \alpha_{ i + 1 }, \dots, \alpha_ n ) & \alpha_i^{ -1 }
        \end{bmatrix} \in G_{ n + 1 }^\sigma,
    \]
    \[
        p( \alpha ): =  \begin{bmatrix}
            1_{ i - 1 } & 0 & 0 & 0 \\
            - \alpha_i^{ -1 } ( \alpha_1, \dots, \alpha_{ i - 1 } ) & \alpha_i^{ -1 } & - \alpha_i^{ -1 }( \alpha_{ i + 1 }, \dots, \alpha_n ) & 1 \\
            0 & 0 & 1_{ n - i } & 0 \\
            0 & 0 & 0 & \alpha_i
        \end{bmatrix} \in G_{ n + 1 }^\sigma,
    \]
    and $ p_{11}( \alpha ): = \text{ the upper-left } n \times n \text{ block of } p( \alpha ) $. A direct computation shows that for each $ \alpha \in F_i^n $,
    \[
        l( \alpha ) =  p( \alpha ) \delta( \alpha ).
    \]
    In order to estimate $ \oZ_{ \mathrm{abs}'', i } $, we make the following preliminary calculations. Let $ e_n^{ ( i ) } $ denote the $i$-th standard basis row vector of $ F^n $. For each $ x \in F^n $ and $ h \in G_n $,
    \begin{equation}
        \label{cpt-lization}
        \begin{aligned}
            \CF_{ \overline{\psi} } \mleft( \Phi_{ h, l( \alpha ) } \mright) (x) = \ & \int_{ E^n } \Phi \mleft( h \mleft[ p_{11}( \alpha ), \trans \mleft( \alpha_i y + e_n^{ (i) } \mright) \mright] \delta( \alpha ) \mright) \overline{ \psi } \mleft( x \trans y \mright) \od \! y\\
            = \ & | \alpha_i |_E^{ - n } \mleft| p_{11}( \alpha ) \mright|_E \\
            & \int_{ E^n } \Phi \mleft( h p_{11}( \alpha ) \mleft[ 1_n, \trans y \mright] \delta( \alpha ) \mright) \overline{ \psi } \mleft( \alpha_i^{ -1 } x p_{11}( \alpha ) \trans y \mright) \psi \mleft( \alpha_i^{ -1 } x \trans e_n^{ (i) } \mright) \od \! y\\
            = \ & | \alpha_i |_E^{ - n - 1 } \CF_{ \overline{\psi} } \mleft( \Phi_{ h p_{11}( \alpha ), \delta( \alpha ) } \mright) \mleft( \alpha_i^{-1} x p_{11}( \alpha ) \mright),
        \end{aligned}
    \end{equation}
    where we change the variable $ y \mapsto \alpha_i^{ - 1 } \mleft( y \trans p_{11}( \alpha ) - e_n^{ (i) } \mright) $ in the second equality. The third equality follows from the triviality of $ \psi $ on $ F $. 
    
    We can now estimate $ \oZ_{ \mathrm{abs}'',i } $. By \eqref{cpt-lization},
    \begin{equation}
        \label{cpt-lization2}
        \begin{aligned}
            & \oZ_{ \mathrm{abs} } \mleft( s, W_{ h^{ -1 }.f }, \mleft. \CF_{ \overline{ \psi } } \mleft( \Phi_{ h, l( \alpha ) } \mright) \mright|_{ F^n } \mright)\\
            = \ & | \alpha_i |_E^{ - n - 1 } \int_{ N_n^\sigma \backslash G_n^\sigma } \mleft| W_f \mleft( gh^{ -1 } \mright) \mright| \mleft| \CF_{ \overline{\psi} } \mleft( \Phi_{ h p_{11}( \alpha ), \delta( \alpha ) } \mright) \mleft( \alpha_i^{-1} e_n g p_{11}( \alpha ) \mright) \mright| |g|^{ \Re(s) }_F \od \! g\\
            = \ & | \alpha_i |_F^{ ( \Re(s) - 2 ) ( n + 1 ) } \int_{ N_n^\sigma \backslash G_n^\sigma } \mleft| W_f \mleft( \alpha_i g \mleft( h p_{11}( \alpha ) \mright)^{ -1 } \mright) \mright| \mleft| \CF_{ \overline{\psi} } \mleft( \Phi_{ h p_{11}( \alpha ), \delta( \alpha ) } \mright) \mleft( e_n g \mright) \mright| |g|^{ \Re(s) }_F \od \! g\\
            = \ & | \alpha_i |_F^{ ( \Re(s) - 2 ) ( n + 1 ) + 2 \sum_{ j = 1 }^n \Re( \chi_j ) } \oZ_{ \mathrm{abs} } \mleft( s, W_{ \mleft( h p_{11}( \alpha ) \mright)^{ -1 }.f }, \mleft. \CF_{ \overline{ \psi } } \mleft( \Phi_{ hp_{11}( \alpha ), \delta( \alpha ) } \mright) \mright|_{ F^n } \mright).
        \end{aligned}
    \end{equation}
    By definition, for each $ \alpha \in F_i^n $, 
    \[
        \max \{ \| \alpha \|_F, 1 \} \ge \max \{ | \alpha_i |_F, 1 \} = | \alpha_i |_F. 
    \]
    Therefore, combining this with \eqref{cpt-lization2} and making the change of variables $ h \mapsto h p_{11}( \alpha )^{ -1 } $, we have
    \begin{equation}
        \label{upperbound-Zabs''i}
        \begin{aligned}
            \oZ_{ \mathrm{abs}'', i } \le \ & \int_{ F_i^n } | \alpha_i |_F^{ -B( s, \chi' ) + ( \Re(s) - 2 ) ( n + 1 ) + 2 \mleft( \sum_{ j = 1 }^n \Re( \chi_j ) \mright) +  n + 1 + 2\Re( \chi_{ n + 1 } ) } \int_{ G_n } |h|_E^{ ( n + 1 ) / 2 + \Re( \chi_{ n + 1 } ) }\\
            & \oZ_{ \mathrm{abs} } \mleft( s, W_{ h^{ -1 }.f }, \mleft. \CF_{ \overline{ \psi } } \mleft( \Phi_{ h, \delta( \alpha ) } \mright) \mright|_{ F^n } \mright) \od \! h \od \! \alpha\\
            = \ & \int_{ F_i^n } | \alpha_i |_F^{ - ( n + 1 ) } \int_{ G_n } |h|_E^{ ( n + 1 ) / 2 + \Re( \chi_{ n + 1 } ) } \oZ_{ \mathrm{abs} } \mleft( s, W_{ h^{ -1 }.f }, \mleft. \CF_{ \overline{ \psi } } \mleft( \Phi_{ h, \delta( \alpha ) } \mright) \mright|_{ F^n } \mright) \od \! h \od \! \alpha\\
            \le \ & \Theta'( \chi', \mathcal{V}, \Delta_i, \Phi, f ) \int_{ F_i^n } | \alpha_i |_F^{ - ( n + 1 ) } \od \! \alpha. 
        \end{aligned}
    \end{equation}
    It is finite when \eqref{lowerbound-chi-(n+1)-2} is satisfied. The last inequality holds because of \eqref{out-int-Zabs''} and the fact that for each $ \alpha \in F_i^n $, $ \delta( \alpha ) $ lies in the following compact subset of $ G_{ n + 1 }^\sigma $:
    \[
        \Delta_i: = \Set{ 
        \begin{bmatrix}
            1_{ i - 1 } & 0 & 0 & 0 \\
            0           & 0 & 0 & -1 \\
            0 & 0 & 1_{ n - i } & 0 \\
            x & 1 & y & w
        \end{bmatrix} | x \in F_0^{ i - 1 }, y \in F_0^{ n - i }, w \in F_0^1 }.
    \]
    
    Set
    \[
        \displaystyle C = \max \mleft\{ -\frac{ n + 1 }{2} \min_{ s \in \mathcal{V} } \Re(s) - \sum_{ i = 1 }^n \Re( \chi_i ), M( \mathcal{V}, \chi ) + \frac{ n + 1 }{2} \mright\}.
    \]
    Then the inequality $ \Re( \chi_{ n + 1 } ) > C $ implies both inequalities \eqref{lowerbound-chi(n+1)} and \eqref{lowerbound-chi-(n+1)-2}. Hence, putting \eqref{Zabs'}, \eqref{upperbound-Zabs'}, \eqref{Zabs''}, \eqref{upperbound-Zabs''0}, and \eqref{upperbound-Zabs''i} together, we obtain 
    \[
        \oZ_{ \mathrm{abs}' } \le \Theta ( s, \chi' ) \sum_{ i = 0 }^n \oZ_{ \mathrm{abs}'', i } < \infty.
    \]
\end{proof}

\subsection{\texorpdfstring{$ \Lambda $}{Lambda}-side: Formal computation}

For the moment, we perform the following calculations formally. The absolute convergence and the changes of order of integration will be justified in Section \ref{subsec: L-side-convergence}. We introduce some necessary matrices and relevant results. For positive integers $i$ and $j$, define 
\[
    \begin{aligned}
        & \mathscr{b}_i: = 
        \begin{bmatrix}
            1 \\
            1 & 1 \\
            \vdots & \vdots & \ddots \\
            1 & 1 & \cdots & 1
        \end{bmatrix}
    \in \GL_i( \BZ ), \quad
    && \mathscr{m}_{ i, j }: = \trans v_i v_j = 
        \begin{bmatrix}
            1 & 1 & \cdots & 1 \\
            1 & 1 & \cdots & 1 \\
            \vdots & \vdots & \ddots & \vdots \\
            1 & 1 & \cdots & 1
        \end{bmatrix}
    \in \BZ^{ i \times j },\\
    & e_i: = ( 0, 0, \dots, 0, 1 ) \in \BZ^i,
    && v_i: = ( 1, 1, \dots, 1, 1 ) \in \BZ^i,\\
    & e_i': = ( 1, 0, \dots, 0 ,0 ) \in \BZ^i.
    \end{aligned}  
\]
For each integer $ n \ge 2 $, we define $ \mathscr{q}_n $ by
\[
    \begingroup
        \renewcommand{\arraystretch}{2}
        \mathscr{q}_n: = 
        \begin{bmatrix}
            -\mathscr{b}_{ \lfloor ( n - 1 )/2 \rfloor } & 0 & 0 & 0 \\
            \displaystyle \frac{ ( -1 )^{ n + 1 } }{ 1 - \tau } v_{ \lfloor( n - 1 ) / 2 \rfloor } & \displaystyle \frac{ ( - 1 )^{ n + 1 } }{ 1 - \tau } & 0 & 0 \\
            \displaystyle \frac{1}{ 1 - \tau } \mathscr{m}_{\lfloor n / 2 \rfloor-1,\lfloor( n - 1 ) / 2 \rfloor} & \displaystyle\frac{1}{ 1 - \tau } \trans \mleft( v_{\lfloor n / 2 \rfloor - 1 } \mright) & \mathscr{b}_{ \lfloor n / 2 \rfloor - 1 } & 0 \\
            v_{ \lfloor ( n - 1 ) / 2 \rfloor } & 1 & ( 1 - \tau ) v_{ \lfloor n / 2 \rfloor - 1 } & 1 - \tau
        \end{bmatrix}
        \in \overline{B}_n.
    \endgroup
\]
For $ n \ge 2 $, the matrix $ \mathscr{p}_n $ is defined by
\[
    \begingroup
        \renewcommand{\arraystretch}{2}
        \mathscr{p}_n: = 
        \begin{bmatrix}
            - \mleft( \mathscr{b}_{ \lfloor n / 2 \rfloor } \mright)^{ -1 } & 0 & 0 \\
            e_{ \lfloor n / 2 \rfloor } & e_{ \lfloor ( n + 1 ) / 2 \rfloor - 1 }' & 1 \\
            0 & - \trans \mleft( \mathscr{b}_{ \lfloor ( n + 1 ) / 2 \rfloor - 1 } \mright)^{-1} & 0
        \end{bmatrix}
        \in G_n^\sigma.
    \endgroup
\]
We adopt the standard conventions for zero-dimensional matrices and vectors in the definitions above. A direct computation shows that
\begin{equation}
    \label{ztildez}
    \mathscr{q}_{ n + 1 } z_{ n + 1 } \mathscr{p}_{ n + 1 } = 
    \begin{cases}
        \begin{bmatrix}
            z_n & \displaystyle \frac{1}{ 1 - \tau } 
            \begin{bmatrix}
                0 \\
                \trans v_r
            \end{bmatrix}
            \\ 
            0 & 1
        \end{bmatrix}
        , & \text{if } n = 2r,\\
        \begin{bmatrix}
            z_n & \displaystyle \frac{1}{ 1 - \tau }
            \begin{bmatrix}
                - \tau \trans e_{ r + 1 } \\
                \trans v_r 
            \end{bmatrix}
            \\ 
            0 & 1
        \end{bmatrix}
        , & \text{if } n = 2r + 1.
    \end{cases}
    =: \widetilde{z}_{ n + 1 }
\end{equation}
and 
\begin{equation}
    \label{vPe}
    v_{ n + 1 } \mathscr{p}_{ n + 1 } = e_{ n + 1 }.
\end{equation}
Consequently, for each $ u = 
\begin{bmatrix}
    1_n & \trans \beta \\
     & 1
\end{bmatrix}
\in U_{ n + 1 }^\sigma $ with $ \beta \in F^n $,
\begin{equation}
    \label{tilde-z-u}
    \begin{aligned}
        [ 1_n, 0 ] \widetilde{z}_{ n + 1 } u = \ & 
        \begin{cases}
            \mleft[ z_n, z_n \trans \beta + \displaystyle \frac{1}{ 1 - \tau }
            \begin{bmatrix}
                0 \\
                \trans v_r
            \end{bmatrix}
            \mright], & \text{if } n = 2r,\\[2.5ex]
            \mleft[ z_n, z_n \trans \beta + \displaystyle \frac{1}{ 1 - \tau }
            \begin{bmatrix}
                - \tau \trans e_{ r + 1 } \\
                \trans v_r
            \end{bmatrix}
            \mright], & \text{if } n = 2r + 1, 
        \end{cases}
        \\ 
        = \ & z_n \mleft[ 1_n, \trans ( \beta + \beta_0 ) + \frac{ \tau }{ 1 - \tau^2 } \trans \mleft( - v_{ \lfloor ( n + 1 ) / 2 \rfloor }, v_{ \lfloor n / 2 \rfloor } \mright) \mright],
    \end{aligned}
\end{equation}
where $ \beta_0: = ( 1 - \tau^2 )^{ -1 } \mleft( - \tau^2 v_{ \lfloor ( n + 1 ) / 2 \rfloor }, v_{ \lfloor n / 2 \rfloor } \mright) \in F^n $. Define
\[
    \nu_{n}: = \frac{ 2 \tau^2 }{ 1 - \tau^2 }
    \begin{bmatrix}
        & - w_{ \lfloor ( n + 1 ) / 2\rfloor} \\
        w_{\lfloor n / 2 \rfloor}
    \end{bmatrix}
    \in G^\sigma_n.
\]
Then, by \eqref{tilde-z-u}, we have
\begin{equation}
    \label{tildezunu}
    [ 1_n, 0 ] \widetilde{z}_{ n + 1 } u \nu_{n}^+ = z_n \nu_n \mleft[ 1_n, \nu_n^{ -1 } \trans ( \beta + \beta_0 ) + \frac{ \tau }{ 2 \tau^2 } \trans v_n \mright].
\end{equation}

Let $ K_4( \chi ): = \displaystyle \prod_{ i = 1 }^{ \lfloor ( n + 1 ) / 2 \rfloor } \chi_i( -1 ) $ and $ K_5( \chi ): = \displaystyle \prod_{ i = 1 }^n \chi_i \mleft( 2 \tau^2 ( 1 - \tau^2 )^{ - 1 } \mright) $. Then, for all $ g \in G_n $, we have
\begin{equation}
    \label{omegaznuz}
    f( z_n \nu_n g ) = K_4( \chi ) K_5( \chi ) f \mleft( w_n z_n^\iota g \mright),
\end{equation}
since
\[
    z_n \nu_{n} = \frac{ 2\tau^2 }{ 1 - \tau^2 }
    \begin{bmatrix}
        -1_{ \lfloor ( n + 1 ) / 2 \rfloor } \\
        & 1_{ \lfloor n / 2 \rfloor }
    \end{bmatrix}
    w_n z_n^\iota.
\]
Recall that $ f' = \mathrm{g}_{ \Phi, f, \chi' }^+ \in I( \chi' ) $ and the diagonal elements of $ \mathscr{q}_{ n + 1  } $ are 
\[
    \underbrace{ -1, \dots, -1 }_{ \lfloor n / 2 \rfloor }, \frac{ ( -1 )^n }{ 1 -\tau }, \underbrace{ 1, \dots, 1 }_{ \lfloor ( n + 1 ) / 2 \rfloor - 1 }, 1 - \tau.
\]
Accordingly, writing 
\[
    K_6( \chi' ): = \left| 1 - \tau^2 \right|_F^{ - \lfloor ( n + 1 ) / 2 \rfloor } \mleft( \chi_{ \lfloor n / 2 \rfloor + 1 } \chi_{ n + 1 }^{-1} \mright)( 1 - \tau )
\]
for short, we obtain
\begin{equation}
    \label{f'Q}
    \begin{aligned}
        f'(g')=K_4( \chi )K_6( \chi' ) f'(\mathscr{q}_{n+1}g')
    \end{aligned}
\end{equation}
for all $ g'\in G_{ n + 1 } $. For $ \phi \in \CS( F^{ n + 1 } ) $, it follows from \eqref{f'Q}, \eqref{ztildez}, and \eqref{vPe} that
\[
\begin{aligned}
        \Lambda( s, f', \phi ) = \ & \int_{ G_{n+1}^\sigma } f'( z_{ n + 1 } g' ) \phi( v_{ n + 1 } g' ) | g' |_F^s \od \! g'\\
        = \ & K_4( \chi ) K_6( \chi' ) \int_{ G_{ n + 1 }^\sigma } f'( \mathscr{q}_{ n + 1 } z_{ n + 1 } \mathscr{p}_{ n + 1 } g' ) \phi( v_{ n + 1 } \mathscr{p}_{ n + 1 } g' ) | g' |_F^s \od \! g'\\
        = \ & K_4( \chi ) K_6( \chi' ) \int_{ G_{ n + 1 }^\sigma } f'( \widetilde{z}_{ n + 1 } g' ) \phi( e_{ n + 1 } g' ) | g' |_F^s \od \! g'.
    \end{aligned}
\]
Formally replacing $ g' \in G_{n+1}^\sigma $ with $ u g^+ l $ for $ u \in U_{ n + 1 }^\sigma $, $ g \in G_n^\sigma $, and $ l \in L_{ n + 1 }^\sigma $ yields
\begin{equation}
    \label{ind-lambda-2r-1}
    \begin{aligned}
        & \Lambda( s, f', \phi )\\
        = \ & K_4( \chi ) K_6( \chi' ) \int_{ U_{ n + 1 }^\sigma } \int_{ G_n^\sigma } \int_{ L_{ n + 1 }^\sigma } f' \mleft( \widetilde{z}_{ n + 1 } u g^+ l \mright) \phi( e_{ n + 1 } l ) |g|^{ s - 1 }_F |l|^s_F \od \! l \od \! g \od \! u,\\
        = \ & K_4( \chi ) K_6( \chi' ) | \nu_n |_F^{ s - 1 } \int_{ U_{ n + 1 }^\sigma } \int_{ G_n^\sigma } \int_{ L_{ n + 1 }^\sigma } f' \mleft( \widetilde{z}_{ n + 1 } u( \nu_n g )^+ l \mright) \phi( e_{ n + 1 } l ) |g|^{ s - 1 }_F |l|^s_F \od \! l \od \! g \od \! u,
    \end{aligned}
\end{equation}
where the last equality follows from the change of variables $ g \mapsto\nu_n g $. Write $ u = 
\begin{bmatrix}
    1_n & \trans \beta\\
     & 1
\end{bmatrix}
$ with $ \beta \in F^n $. Then $ f' \mleft( \widetilde{z}_{ n + 1 } u( \nu_n g )^+ l \mright) $ is unfolded according to \eqref{def-godement} and \eqref{tildezunu} as follows:
\[
    \begin{aligned}
        f' \mleft( \widetilde{z}_{ n + 1 } u( \nu_n g )^+ l \mright) = \ & \chi_{ n + 1 } \mleft( ( \nu_n g )^+ l \mright) \mleft| ( \nu_n g )^+ l \mright|_E^{ n / 2 }\\
        & \int_{ G_n } \Phi \mleft( [ h, 0 ] \widetilde{z}_{ n + 1 } u( \nu_n g )^+ l \mright) f \mleft( h^{ -1 } \mright) \chi_{ n + 1 }(h) |h|_E^{ ( n + 1 ) / 2 } \od \! h\\
        = \ & \chi_{ n + 1 } ( \nu_n g ) \chi_{ n + 1 }(l) | \nu_n g |_F^n |l|_F^n \int_{ G_n } f \mleft( h^{ -1 } \mright) \chi_{ n + 1 }(h) |h|_E^{ ( n + 1 ) / 2 }\\
        & \Phi \mleft( h z_n \nu_n \mleft[ 1_n, \nu_n^{ -1 } \trans ( \beta + \beta_0 ) + \frac{ \tau }{ 2 \tau^2 } \trans v_n \mright] g^+ l \mright) \od \! h\\
        = \ & \chi_{ n + 1 }( \nu_n g ) \chi_{ n + 1 }(l) | \nu_n g |_F^n |l|_F^n \int_{ G_n } f \mleft( h^{ -1 } \mright) \chi_{ n + 1 }(h) |h|_E^{ ( n + 1 ) / 2 }\\
        & \Phi \mleft( h z_n \nu_n g \mleft[ 1_n, ( \nu_n g )^{ -1 } \trans ( \beta + \beta_0 ) + \frac{ \tau }{ 2 \tau^2 } g^{ -1 } \trans v_n \mright] l \mright) \od \! h.
    \end{aligned}
\]
Changing the variable $ h \mapsto h( z_n \nu_n g )^{ -1 } $ and using \eqref{omegaznuz}, we obtain
\begin{equation}
    \label{indlambda2r2}
    \begin{aligned}
        f' \mleft( \widetilde{z}_{ n + 1 } u( \nu_n g )^+ l \mright)
        = \ & | \nu_n g |_F^{ -1 } \chi_{ n + 1 }(l) |l|_F^n \int_{ G_n } f \mleft( z_n\nu_ngh^{-1} \mright) \chi_{n+1} (h) |h|_E^{ (n+1) / 2 }\\
        & \Phi \mleft( h \mleft[ 1_n, ( \nu_n g )^{ -1 } \trans ( \beta + \beta_0 ) + \frac{ \tau }{ 2 \tau^2 } g^{ -1 } \trans v_n \mright] l \mright) \od \! h\\
        = \ & K_4( \chi ) K_5( \chi ) | \nu_n g |_F^{ -1 } \chi_{ n + 1 }(l) |l|_F^n \int_{ G_n } f \mleft( w_n z_n^\iota g h^{ -1 } \mright) \chi_{ n + 1 }(h)\\
        & |h|_E^{ ( n + 1 ) / 2 } \Phi \mleft( h \mleft [1_n, ( \nu_n g )^{ -1 } \trans ( \beta + \beta_0 ) + \frac{ \tau }{ 2 \tau^2 } g^{ -1 } \trans v_n \mright] l \mright) \od \! h.
    \end{aligned}
\end{equation}
By analogy with the definition of $ t \circ \Phi' $ before \eqref{Zabs-lambda}, we define $ ( t \circ \Phi')( y_1, y_2 ): = \Phi'( ty_1, ty_2 ) $ for $ t \in F^\times $ and $ \Phi' \in \CS( F^n \times F^n ) $. For $ y_1, y_2 \in F^n $ and $ \Phi'' \in \CS( E^n ) $, define $ ( \Phi'' )_F \in \CS( F^n \times F^n ) $ by $ \mleft( \Phi'' \mright)_F( y_1, y_2 ): = \Phi'' ( y_1 + \tau y_2 ) $. Then we have
\begin{equation}
    \label{indlambda2r3}
    \begin{aligned}
        & \int_{ F^n } \Phi \mleft( h \mleft[ 1_n, ( \nu_n g )^{ -1 } \trans ( \beta + \beta_0 ) + \frac{ \tau }{ 2 \tau^2 } g^{ -1 } \trans v_n \mright] l \mright) \od \! \beta\\
        = \ & | \nu_n g |_F | 2 \tau^2 |_F^{ -n } \int_{ F^n } \Phi \mleft( h \mleft[ 1_n, \frac{1}{ 2 \tau^2 } \trans \beta + \tau \trans \mleft( \frac{1}{ 2 \tau^2 } v_n g^\iota \mright) \mright] l \mright) \od \! \beta\\
        = \ & | \nu_n g |_F | 2 \tau^2 |_F^{ -n } \int_{ F^n } ( \Phi_{ h, l } )_F \mleft( \frac{1}{ 2 \tau^2 } \beta, \frac{1}{ 2 \tau^2 } v_n g^\iota \mright) \od \! \beta\\
        = \ &| \nu_n g |_F | 2 \tau^2 |_F^{ -n } \CF_{ \overline{ \psi' } }^1 \mleft( ( 2 \tau^2 )^{ -1 } \circ ( \Phi_{ h, l } )_F \mright) ( 0, v_n g^\iota ),
    \end{aligned}
\end{equation}
where $ \CF_{\overline{\psi'}}^1 $ denotes the Fourier transform in the first $n$ variables. 

Putting $(\ref{ind-lambda-2r-1})$, $(\ref{indlambda2r2})$, and $(\ref{indlambda2r3})$ together and formally changing the order of integration, we obtain
\[
    \begin{aligned}
        \Lambda( s, f', \phi ) = \ & K_5( \chi ) K_6( \chi' ) | \nu_n |_F^{ s - 1 } | 2\tau^2 |_F^{ -n }\\
        & \int_{ L^\sigma_{ n + 1 } } \chi_{ n + 1 }(l) |l|_F^{ n + s } \phi( e_{ n + 1 } l ) \int_{ G_n } \chi_{ n + 1 }(h)|h|_E^{ ( n + 1 ) / 2 }\\
        & \int_{ G_n^\sigma } f \mleft( w_n z_n^\iota g h^{ -1 } \mright) \CF_{ \overline{ \psi' } }^1 \mleft( ( 2 \tau^2 )^{ -1 } \circ ( \Phi_{ h, l } )_F \mright) ( 0, v_n g^\iota ) |g|_F^{ s - 1 } \od \! g \od \! h \od \! l.
    \end{aligned}
\]
Note that
\[
    f \mleft( w_n z_n^\iota g h^{ -1 } \mright) = h^{ -1 }.f ( w_n z_n^\iota g ) = \widetilde{ h^{ -1 }. f }( z_n g^\iota ).
\]
Making the change of variables $ g \mapsto g^\iota $ in the inner integral above, we obtain
\[
    \begin{aligned}
        &\int_{ G_n^\sigma } \widetilde{ h^{ -1 }.f }( z_n g ) \CF_{ \overline{ \psi' } }^1 \mleft( ( 2 \tau^2 )^{ -1 } \circ ( \Phi_{ h, l } )_F \mright) ( 0, v_n g )|g|_F^{ 1 - s } \od \! g\\
        = \ & \Lambda \mleft( 1 - s, \widetilde{ h^{ -1 }. f }, \CF_{ \overline{ \psi' } }^1 \mleft( ( 2 \tau^2 )^{ -1 } \circ ( \Phi_{ h, l } )_F \mright) ( 0, \cdot ) \mright).
    \end{aligned}
\]
Therefore,
\begin{equation}
    \label{evenlambdaside}
    \begin{aligned}
        \Lambda(s,f',\phi) =  \ & K_5( \chi ) K_6( \chi' ) | \nu_n |_F^{ s - 1 } | 2 \tau^2 |_F^{ - n }\\
        & \int_{ L^\sigma_{ n + 1 } } \chi_{ n + 1 }(l) |l|_F^{ n + s } \phi( e_{ n + 1 } l ) \int_{ G_n } \chi_{ n + 1 }(h) |h|_E^{ ( n + 1 ) / 2 }\\
        & \Lambda \mleft( 1 - s, \widetilde{ h^{ -1 }. f }, \CF_{ \overline{ \psi' } }^1 \mleft( ( 2 \tau^2 )^{ -1 } \circ ( \Phi_{ h, l } )_F \mright) ( 0, \cdot ) \mright) \od \! h \od \! l.
    \end{aligned}
\end{equation}

\section{Proofs of \texorpdfstring{$ ( {\rm MF}_n ) $}{MFn} and \texorpdfstring{$ ( {\rm FE}'_n ) $}{FE'n}}

Following the approach of \cite{JLS26}, we establish the analytic properties of the $ \Lambda $-integral through the recurrence relations, unlike those of the $ \oZ $-integral, which are established independently. We therefore defer the treatment of the analytic issues on the $ \Lambda $-side until this section. The logical structure of the induction is illustrated in the following diagram. 
\begin{figure}[H]
    \centering
    \begin{tikzcd}[column sep = 1.5em, row sep = 1.5em]
        & ( {\rm FE}'_n )
        \arrow[dd] \arrow[dr, no head, end anchor=center]
        & & & &
        ( {\rm FE}'_{ n + 1 } )
        \arrow[dd] \arrow[dr, no head, end anchor=center]
        & & \\
        \cdots \arrow[ur]
        &
        & |[inner sep=0pt, outer sep=0pt]| {}
        \arrow[r, start anchor=center, end anchor=west]
        & ( {\rm L}_{ n + 1 } ) \arrow[r]
        & ( {\rm IL}_{ n + 1 } ) \arrow[ur]
        &
        & |[inner sep=0pt, outer sep=0pt]| {}
        \arrow[r, start anchor=center, end anchor=west]
        & \cdots \\
        & ( {\rm MF}_n )
        \arrow[ur, no head, end anchor=center]
        & & & &
        ( {\rm MF}_{ n + 1 } )
        \arrow[ur, no head, end anchor=center]
        & &
    \end{tikzcd}
    \caption{The logical structure of the induction}
    \label{fig:induction}
\end{figure}
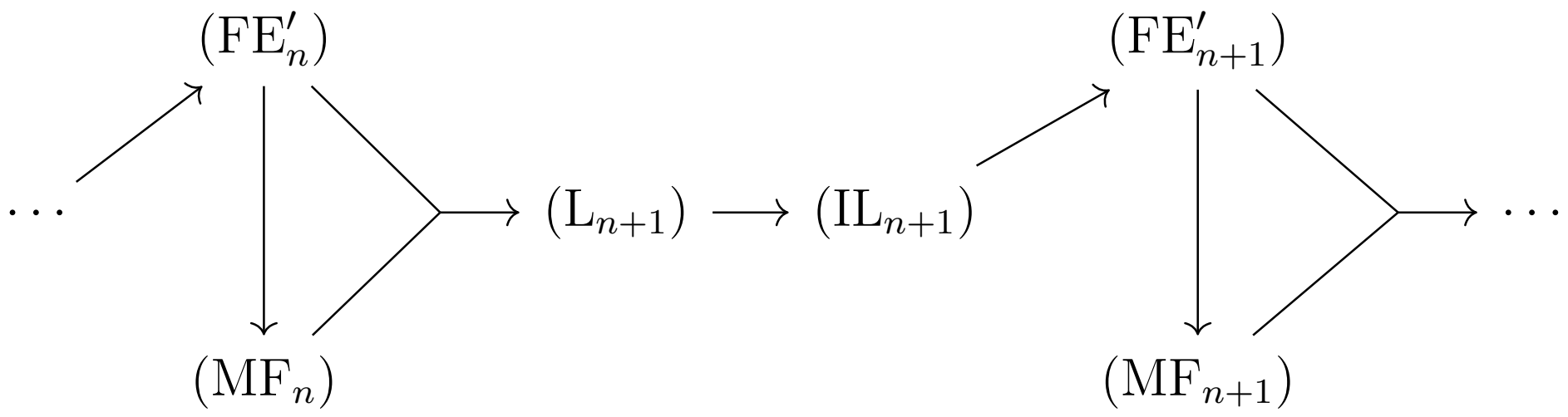
Here $ ( {\rm L}_n ) $ denotes the absolute convergence of the $ \Lambda $-integral of degree $ n $ when $ \Re( \chi_n ) $ is sufficiently large, and $ ({\rm IL}_n) $ denotes the justification of the interchanges of integrals on the $ \Lambda $-side of degree $ n $. Both $ ( {\rm L}_{ n + 1 } ) $ and $ ( {\rm IL}_{ n + 1 } ) $ will be proved in Section \ref{subsec: L-side-convergence}, and $ ( {\rm MF}_{ n + 1 } ) $ and $ ( {\rm FE}'_{ n + 1 } ) $ will be proved in Section \ref{subsec: FE'}.

The induction starts at $n=1$. In this case, $ \Lambda( s, f, \phi ) = \oZ( s, W_f, \phi ) $, so $ ( {\rm MF}_1 ) $ holds. Moreover, $ ( {\rm FE}'_1 ) $ is precisely the local functional equation in Tate's thesis
for the character $ \As ( \chi_1 ) $.

\subsection{\texorpdfstring{$ \Lambda $}{Lambda}-side: Convergence}
\label{subsec: L-side-convergence}

 In this subsection, we first establish the absolute convergence of the integral $ \Lambda( s, f', \phi ) $ when $ \Re( \chi_{ n + 1 } ) $ is sufficiently large, given that both $ ({\rm FE}_n' ) $ and $ ({\rm MF}_n) $ hold. We then use this result to justify the interchanges of integrals in the preceding computations on the $ \Lambda $-side. We first consider the case where $ s \in \BR $, all the characters are positive-valued, and all the functions involved are non-negative.

\begin{lem}
    \label{lem-cvgc-lambda}
    Assume that $ \chi' $ is positive-valued and that the functions $ f \in I( \chi ), \Phi \in C_c^\infty( \mathcal{Y}_n ) $, and $ \phi \in \CS ( F^{ n + 1 } ) $ are non-negative. Set $ f' = \mathrm{g}_{ \Phi, f, \chi' }^+ $. There exists a constant $ C > 0 $, depending only on $ n $, $ s $ and $ \chi $, such that the integral
    \[
        \Lambda( s, f', \phi ) = \int_{ G_{ n + 1 }^\sigma } f'( z_{ n + 1 } g ) \phi( v_{ n + 1 } g ) |g|_F^s \od \! g 
    \]
 converges absolutely whenever $ s \in \Omega^n_\chi \cap \BR $ and $ \Re( \chi_{ n + 1 } ) > C $.
\end{lem}

\begin{proof}
    By \eqref{def-godement}, $ f' $ is also non-negative. Since all the integrands involved in the calculations leading to \eqref{evenlambdaside} are non-negative, Tonelli's theorem implies that \eqref{evenlambdaside} holds. For any $ \Phi'' \in \CS( E^n ) $ and $ x_1, x_2 \in F^n $, it is straightforward to check that
    \[
        \CF_{ \overline{ \psi } }( \Phi'' )( x_1 + \tau x_2 ) = | 2 \tau^2 |_F^{ -n } \CF_{ \overline{ \psi' } }^1 \CF_{ \overline{ \psi' } }^2 \mleft( ( 2 \tau^2 )^{ -1 } \circ \Phi''_F \mright) ( x_2, x_1 ).
    \]
    ($ \Phi''_F $ is defined before \eqref{indlambda2r3}). Set $ x_2 = 0 $ and $ \Phi'' = \Phi_{ h, l } $, and apply the Fourier inversion formula. Then we have
    \[
        \CF_{ \overline{ \psi' } }^1 \mleft( ( 2 \tau^2 )^{ -1 } \circ ( \Phi_{ h, l } )_F \mright) ( 0, \cdot ) = | 2 \tau^2 |_F^n \CF_{ \psi' } \mleft( \mleft. \CF_{ \overline{ \psi } } ( \Phi_{ h, l } ) \mright|_{ F^n } \mright) .
    \]
    By the induction hypothesis ($ { \rm FE }'_n $) (Theorem \ref{thm:FE'_n}), we have
    \begin{equation}
        \label{two-lambdas}
        \begin{aligned}
            & \Lambda \mleft( 1 - s, \widetilde{ h^{ -1 }. f }, \CF_{ \overline{ \psi' } }^1 \mleft( ( 2 \tau^2 )^{ -1 } \circ ( \Phi_{ h, l } )_F \mright) ( 0, \cdot ) \mright)\\
            = \ & | 2 \tau^2 |_F^n \cdot \Lambda \mleft( 1 - s, \widetilde{ h^{ -1 }. f }, \CF_{ \psi' } \mleft( \mleft. \CF_{ \overline{ \psi } } ( \Phi_{ h, l } ) \mright|_{ F^n } \mright) \mright)\\
            = \ & K_7( s, \chi, \psi ) \Lambda \mleft( s, h^{ -1 }. f, \mleft. \CF_{ \overline{ \psi } }( \Phi_{ h, l } ) \mright|_{ F^n } \mright),
        \end{aligned}
    \end{equation}
    where
    \[
        \begin{aligned}
            K_7( s, \chi, \psi ) = \ & | 2\tau^2 |_F^n \cdot \mleft| \frac{ 1 - \tau^2 }{ 2 \tau^2 }\mright|_F^{ \lfloor n / 2 \rfloor ( 2 s - 1 ) } \cdot \prod_{ i = 1 }^{ \lfloor  n / 2 \rfloor } \chi_i \chi_{ n + 1 - i } \mleft( \frac{ 1 - \tau^2 }{ 2 \tau^2 } \mright)\\
            \cdot & \kappa( s, \chi, \psi' ) \cdot \prod_{ i = 1 }^{ \lfloor n / 2 \rfloor } \gamma ( s, \chi_i \chi_{ n + 1 - i }^\sigma, \psi ) \chi_{ n + 1 - i }( -1 ).
        \end{aligned}
    \]
    Let $ \Gamma_n( s, \chi, \psi ) $ denote the modifying factor in Theorem \ref{thm:MF_n}. Then, by the induction hypothesis $ ( \mathrm{MF}_n ) $ and the non-negativity of the left-hand side of \eqref{two-lambdas}, we obtain
    \[
        \begin{aligned}
            & \Lambda \mleft( 1 - s, \widetilde{ h^{ -1 }. f }, \CF_{ \overline{ \psi' } }^1 \mleft( ( 2 \tau^2 )^{ -1 } \circ ( \Phi_{ h, l } )_F \mright)( 0, \cdot ) \mright)\\ 
            \le \ & \mleft| \Gamma_n( s, \chi, \psi ) K_7( s, \chi, \psi ) \mright| \oZ_{ \mathrm{abs} } \mleft( s, W_{ h^{ -1 }. f }, \mleft. \CF_{ \overline{ \psi } } ( \Phi_{ h, l } ) \mright|_{ F^n } \mright).
        \end{aligned}
    \]
    Substituting the above inequality into \eqref{evenlambdaside}, we obtain
    \[
        \begin{aligned}
            \Lambda( s, f', \phi ) \le \  & K_5( \chi ) K_6( \chi' ) | \nu_n |_F^{ s - 1 } | 2\tau^2 |_F^{-n}
            \mleft| \Gamma_n( s, \chi, \psi ) K_7( s, \chi, \psi ) \mright| \\
            \cdot & \int_{ L_{ n + 1 }^\sigma } \chi_{ n + 1 }(l) |l|_F^{ n + s } \phi( e_{ n + 1 } l )
            \int_{ G_n } \chi_{ n + 1 }(h) |h|_E^{ ( n + 1 ) / 2 } \\
            \cdot & \oZ_{ \mathrm{abs} } \mleft( s, W_{ h^{-1}.f }, \mleft. \CF_{ \overline{ \psi } }( \Phi_{ h, l } ) \mright|_{ F^n } \mright) \od \! h \od \! l.
        \end{aligned}
    \]
    As shown at the beginning of the proof of Lemma \ref{lem-zeta-fubini}, the integral on the right-hand side above coincides with the absolute-value integral associated with \eqref{zeta-before-fubini}, which is finite. Hence $ \Lambda( s, f', \phi ) $ converges absolutely.
\end{proof}

To establish absolute convergence in the general case, we first construct suitable non-negative dominating functions. For each $ b \in \overline{B}_n $, $ k \in K_n $ and $ f \in I( \chi ) $, we have
\[
    | f(bk) | = \prod_{ i = 1 }^n | b_{ii} |_E^{ \Re( \chi_i ) + i - ( n + 1 ) / 2 } | f(k) | \le \prod_{ i = 1 }^n | b_{ii} |_E^{ \Re( \chi_i ) + i - ( n + 1 ) / 2 } \cdot \max_{ k \in K_n } | f(k) |.
\]
Let $ f_{ \mathrm{abs} }: \overline{B}_n \to \BR_{ \ge 0 } $ denote the function given by the right-hand side of the above inequality. By the Iwasawa decomposition, it extends uniquely to a smooth, non-negative, right $ K_n $-invariant function on $ G_n $. We denote this extended function again by $ f_{ \mathrm{abs} } $. Then, by construction, we have
\[
    f_{ \mathrm{abs} } \in I \mleft( | \cdot |_E^{ \Re( \chi_1 ) }, | \cdot |_E^{ \Re( \chi_2 ) }, \dots, | \cdot |_E^{ \Re( \chi_n ) } \mright).
\]
In the non-Archimedean case, we simply define
\[
    \phi_{ \mathrm{abs} }: = | \phi | \in \CS( F^{ n + 1 } ), \quad \Phi_{ \mathrm{abs} }: = | \Phi | \in C^\infty_c( \mathcal{Y}_n ).
\]
In the Archimedean case, we construct the dominating functions as follows. By the smooth Urysohn lemma (see \cite[Theorem 8.18]{F99}), there exists a non-negative function in $ C_c^\infty( \mathcal{Y}_n ) $ which is identically one on $ \operatorname{Supp}( \Phi ) $. Multiplying this function by $ \sup | \Phi | $, we obtain a non-negative function $ \Phi_{ \mathrm{abs} } \in C_c^\infty( \mathcal{Y}_n ) $ dominating $ | \Phi | $. Let $ \rho : F^{ n + 1 } \to \BR_{ \ge 0 } $ be a smooth function supported on the unit ball with $ \displaystyle \int_{ F^{ n + 1 } } \rho(x) \od \! x = 1 $. By the standard properties of convolution (see \cite[Propositions 8.10 and 8.11]{F99}), the function 
\[
    \phi_{ \mathrm{abs} } ( x ): = \int_{ F^{ n + 1 } } \mleft( \sup_{ \| y' - ( x - y ) \|_F \le 1 } | \phi(y') | \mright) \rho( y ) \od \! y
\]
is a non-negative Schwartz function dominating $ | \phi | $. Thus, in both cases, we have
\[
    | f | \le f_{ \mathrm{abs} }, \quad
    | \phi | \le \phi_{ \mathrm{abs} }, \quad
    | \Phi | \le \Phi_{ \mathrm{abs} }.
\]

\begin{corl}
    There exists a constant $ C > 0 $, depending only on $ n $, $ s $ and $ \chi $, such that $ \Lambda( s, f', \phi ) $ converges absolutely for all $ f' \in I( \chi' ) $ and $ \phi \in \CS( F^{ n + 1 } ) $ whenever $ ( s, \chi ) \in \Omega^n $ and $ \Re( \chi_{ n + 1 } ) > C $.
\end{corl}

\begin{proof}
    By Proposition \ref{prop-godement} (2), it suffices to consider the case where $ f' = \mathrm{g}_{ \Phi, f, \chi' }^+ $ with $ f \in I( \chi ) $ and $ \Phi \in C_c^\infty( \mathcal{Y}_n ) $. By \eqref{def-godement} and the construction of the dominating functions above, we have
    \[
        | f'(g) | \le \mathrm{g}_{ \Phi_{ \mathrm{abs} }, f_{ \mathrm{abs} }, \mleft( | \cdot |_E^{ \Re( \chi_1 ) }, | \cdot |_E^{ \Re( \chi_2 ) }, \dots, | \cdot |_E^{ \Re( \chi_{ n + 1 } ) } \mright) }^+(g) =: (f')_{ \mathrm{abs} } (g)
    \]
    for all $ g \in G_{ n + 1 } $. Recall that $ ( s, \chi ) \in \Omega^n $ if and only if
    \[
        \mleft( \Re(s), \mleft( | \cdot |_E^{ \Re( \chi_1 ) }, | \cdot |_E^{ \Re( \chi_2 ) }, \dots, | \cdot |_E^{ \Re( \chi_n ) } \mright) \mright) \in \Omega^n.
    \]
    Consequently, by Lemma \ref{lem-cvgc-lambda}, there exists a constant $C$, depending only on $ s, n, \chi $, such that
    \[
        \int_{ G_{ n + 1 }^\sigma } | f'( z_{ n + 1 } g ) | | \phi( v_{ n + 1 } g ) | |g|_F^{ \Re(s) } \od \! g
        \le \Lambda \mleft( \Re(s), (f')_{ \mathrm{abs} }, \phi_{ \mathrm{abs} } \mright) < \infty
    \]
    whenever $ ( s, \chi ) \in \Omega^n $ and $ \Re( \chi_{ n + 1 } ) > C $.
\end{proof}

We now justify the interchanges of integrals on the $ \Lambda $-side. Throughout the proof, we assume that $ \Re( \chi_{ n + 1 } ) $ is sufficiently large. Substituting \eqref{indlambda2r2} into \eqref{ind-lambda-2r-1}, we obtain an iterated integral over $ U_{ n + 1 }^\sigma $, $ G_n^\sigma $, $ L_{ n + 1 }^\sigma $, and $ G_n $. It suffices to prove that this integral converges absolutely. Indeed, the absolute value of its integrand is dominated,
up to a positive constant, by the corresponding integrand obtained by replacing $ f $, $ \Phi $, and $ \phi $ with $ f_{ \mathrm{abs} } $, $ \Phi_{ \mathrm{abs} } $, and $ \phi_{ \mathrm{abs} } $, respectively, and replacing each  character by its absolute value and $ s $ by $ \Re(s) $. By Tonelli's theorem, the integral of this dominating
function is, up to a positive constant, equal to
\[
    \Lambda \mleft( \Re(s), (f')_{ \mathrm{abs} }, \phi_{ \mathrm{abs} } \mright),
\]
which is finite by Lemma \ref{lem-cvgc-lambda}. Therefore, Fubini's theorem justifies the change of order of integration in combining \eqref{ind-lambda-2r-1}, \eqref{indlambda2r2}, and \eqref{indlambda2r3}. Consequently, \eqref{evenlambdaside} holds. This completes the computation on the $ \Lambda $-side for degree $ n + 1 $.

\subsection{Proofs of Theorem \ref{thm:MF_n} and Theorem \ref{thm:FE'_n}}
\label{subsec: FE'}

Having established \eqref{evenlambdaside} for $ s \in \Omega_\chi^n $ and  sufficiently large $ \Re( \chi_{ n + 1 } ) $, we now compare \eqref{zetaside} and \eqref{evenlambdaside}. 

We first assume that $ ( s, \chi ) \in \Omega^n $ and $ \Re( \chi_{ n + 1 } ) $ is sufficiently large. By \eqref{two-lambdas} and the induction hypothesis $ ( {\rm MF}_n ) $, we have
\[
    \begin{aligned}
        & \Lambda \mleft( 1 - s, \widetilde{ h^{ -1 }. f }, \CF_{ \overline{ \psi' } }^1 \mleft( ( 2 \tau^2 )^{ -1 } \circ ( \Phi_{ h, l } )_F \mright) ( 0, \cdot ) \mright)\\
        = \ & K_7( s, \chi, \psi ) \Gamma_n( s, \chi, \psi ) \oZ \mleft( s, W_{ h^{ -1 }. f }, \mleft. \CF_{ \overline{ \psi } } ( \Phi_{ h, l } ) \mright|_{ F^n } \mright).
    \end{aligned}
\]
Substituting the above equality into \eqref{evenlambdaside} and comparing it with \eqref{zetaside}, we obtain
\[
    \Lambda( s, f', \phi ) = \ K_5( \chi ) K_6( \chi' ) K_7( s, \chi, \psi ) | \nu_n |_F^{ s - 1 } | 2 \tau^2 |_F^{ -n } \cdot  \Gamma_n( s, \chi, \psi ) \oZ( s, W_{ f' }, \phi ).
\]
Accordingly, using $ ( {\rm MF}_n ) $, we obtain the following recurrence relation for $ \Gamma_{ n + 1 }( s, \chi', \psi ) $.
\[
        \Gamma_{ n + 1 }( s, \chi', \psi ) = \ K_5( \chi ) K_6( \chi' ) K_7( s, \chi, \psi ) | \nu_n |_F^{ s - 1 } | 2 \tau^2 |_F^{ -n } \cdot \Gamma_n( s, \chi, \psi ).
\]
Substituting the expressions for $ K_5( \chi ) $, $ K_6( \chi' ) $, and $ K_7( s, \chi, \psi ) $ into the recurrence relation above, we obtain
\[
    \begin{aligned}
        \Gamma_{ n + 1 }( s, \chi', \psi ) = & \ | 1 - \tau^2 |_F^{ - \lfloor ( n + 1 ) / 2 \rfloor }
        \mleft| \frac{ 2 \tau^2 }{ 1 - \tau^2 } \mright|_F^{ n ( s - 1 ) - \lfloor n / 2 \rfloor ( 2 s - 1 ) }\\
        & \cdot \mleft( \chi_{ \lfloor n / 2 \rfloor + 1 } \chi_{ n + 1 }^{ -1 } \mright)( 1 - \tau ) \cdot \prod_{ i = 1 }^n \chi_i \mleft( \frac{ 2 \tau^2 }{ 1 - \tau^2 } \mright) \cdot \prod_{ i = 1 }^{ \lfloor n / 2 \rfloor } \chi_i \chi_{ n + 1 - i } \mleft( \frac{ 1 - \tau^2 }{ 2 \tau^2 } \mright)\\
        & \cdot \kappa( s, \chi, \psi' ) \cdot \prod_{ i = 1 }^{ \lfloor n / 2 \rfloor } \gamma( s, \chi_i \chi_{ n + 1 - i }^\sigma, \psi ) \chi_{ n + 1 - i }( -1 ) \cdot \Gamma_n( s, \chi, \psi ).
    \end{aligned}
\]
Multiplying these factors together and using the initial value $ \Gamma_1 = 1 $, we obtain the following expression:
\[
    \begin{aligned}
        \Gamma_{ n + 1 }( s, \chi', \psi ) = & \ | 1 - \tau^2 |_F^{ - \lfloor ( n + 1 )^2 / 4 \rfloor }
        \mleft| \frac{ 2 \tau^2 }{ 1 - \tau^2 } \mright|_F^{ \delta( n + 1, s ) }\\
        & \cdot \prod_{ i = 1 }^{ \lfloor ( n + 1 ) / 2 \rfloor }
        \chi_i \chi_{ n + 2 - i }^{ -1 }( 1 - \tau )
        \chi_i \mleft( \frac{ 2 \tau^2 }{ 1 - \tau^2 } \mright)\\
        & \cdot \prod_{ i = 1 }^{ \lfloor ( n + 1 ) / 2 \rfloor }
        \gamma( s, \As( \chi_i ), \psi' )
        \prod_{ 1 \le i < j \le n + 1 - i }
        \gamma( s, \chi_i \chi_j^\sigma, \psi ) \chi_j( -1 ).
    \end{aligned}
\]
By Proposition \ref{prop-godement} (2), we have thus established the equality in Theorem \ref{thm:MF_n} in degree $ n + 1 $ for all $ f' \in I( \chi' ) $ and $ \phi \in \CS( F^{ n + 1 } ) $ whenever $ ( s, \chi ) \in \Omega^n $ and $ \Re( \chi_{ n + 1 } ) $ is sufficiently large.

We now remove the assumption that $ \Re( \chi_{ n + 1 } ) $ is sufficiently large, following the argument in \cite[Proposition 5.4]{JLS26}. Fix $ ( s, \chi' ) \in \Omega^{ n + 1 } $, and for each $ t \in \BC $ put
\[
    \chi'_{ (t) } := \mleft( \chi_1, \chi_2, \dots, \chi_n, \chi_{ n + 1 } | \cdot |_E^t \mright).
\]
Let $ f'_{ (t) } \in I( \chi'_{ (t)} ) $ be the standard section defined by
\[
    f'_{ (t) }( bk ) = | b_{ n + 1 , n + 1 } |^t_E f'( bk ), \qquad b \in \overline{B}_{ n + 1 }, \quad k \in K_{ n + 1 }.
\]
By the preceding computations, we have
\begin{equation}
    \label{std-sec-Lambda-Z}
    \Lambda \mleft( s, f'_{ (t) }, \phi \mright)
    = \Gamma_{ n + 1 } \mleft( s, \chi'_{ (t) }, \psi \mright) \cdot \oZ \mleft( s, W_{ f'_{ (t) } }, \phi \mright)
\end{equation}
whenever $ \Re(t) $ is sufficiently large, with both sides absolutely convergent. Note that the only factor occurring in $ \Gamma_{ n + 1 }( s, \chi'_{ (t) }, \psi ) $ involving $ t $ is 
\[
    \mleft( \chi_1 \mleft( \chi_{ n + 1 } | \cdot |_E^t \mright)^{ -1 } \mright) ( 1 - \tau ) = \mleft( \chi_1 \chi_{ n + 1 }^{ -1 } \mright) ( 1 - \tau ) \cdot \exp \mleft( -t \log| 1 - \tau |_E \mright), 
\]
which implies that $ \Gamma_{ n + 1 }( s, \chi'_{ (t) }, \psi ) $ is entire in $ t $. 

We next show that $ \oZ \mleft( s, W_{ f'_{ (t) } }, \phi \mright) $ is holomorphic on the half-plane
\[
    \Re(t) > - \frac{1}{2} \Re(s) - \Re( \chi_{ n + 1 } ).
\]
Following the argument in \cite[Section 3]{JLS26}, put
\[
    c(t): = \frac{1}{ n + 1 } \mleft( \displaystyle t + \sum_{ i = 1 }^{ n + 1 } \Re( \chi_i ) \mright), \qquad
    f^\circ_{ (t) }(g): = |g|_E^{-c(t)} f'_{ (t) }(g).
\]
Then $ f^\circ_{ (t) } $ is a standard section associated with the inducing characters
\[
    \chi^\circ_{ (t) } := \mleft( \chi_1 | \cdot |_E^{-c(t)}, \dots, \chi_n | \cdot |_E^{-c(t)}, \chi_{ n + 1 } | \cdot |_E^{ t - c(t) } \mright),
\]
whose real parts sum to zero. Moreover, we have
\[
    \oZ \mleft( s, W_{ f'_{ (t) } }, \phi \mright) = \oZ \mleft( s + 2c(t), W_{ f^\circ_{ (t) } }, \phi \mright).
\]
For each $ t_0 $ in the above half-plane, we have
\[
    \Re \mleft( s + 2 c( t_0 ) \mright) > -2 \min \Re \mleft( \chi^\circ_{ ( t_0 ) } \mright).
\]
Put $ \mu_\varepsilon := \mleft| \Re \mleft( \chi^\circ_{ (t_0) } \mright) \mright| - \varepsilon \rho_{ n + 1 } $, where $ \varepsilon > 0 $ is sufficiently small such that
\[
    \varepsilon < \displaystyle \frac{1}{n} \mleft( \Re( s + 2c(t_0) ) + 2 \min \Re \mleft( \chi^\circ_{ (t_0) } \mright) \mright).
\]
Then $ \displaystyle \sum_{ i = 1 }^{ n + 1 } ( \mu_{ \varepsilon } )_i = 0 $, and
\[
    \mleft| \Re \mleft( \chi^\circ_{ (t_0) } \mright) \mright| \prec \mu_\varepsilon, \quad
    \Re( s + 2c(t_0) ) > -2 \min \mu_\varepsilon.
\]
Since the sum of the real parts of $ \chi^\circ_{ (t) } $ equals zero for all $ t $, by continuity we have
\[
    \mleft| \Re \mleft( \chi^\circ_{ (t) } \mright) \mright| \prec \mu_\varepsilon, \quad
    \Re( s + 2c(t) ) > -2 \min \mu_\varepsilon
\]
for all $ t $ in a sufficiently small neighborhood $ U( t_0 ) $ of $ t_0 $. By \cite[Proposition 2.6.1(ii)]{BP21}, the map
\[
    U( t_0 ) \to \mathcal{C}_{ \mu_\varepsilon }, \qquad t \mapsto W_{ f^\circ_{ (t) } }
\]
is holomorphic on this neighborhood. In view of Proposition \ref{prop-right-translation}, it follows that
\[
    U( t_0 ) \to \BC, \qquad t \mapsto \oZ \mleft( s + 2c(t), W_{ f^\circ_{ (t) } }, \phi \mright) = \oZ \mleft( s, W_{ f'_{ (t) } }, \phi \mright)
\]
is holomorphic on this neighborhood. Since $ t_0 $ is arbitrary, the function
\begin{equation}
    \label{target-function}
    t \mapsto \Gamma_{ n + 1 } \mleft( s, \chi'_{ (t) }, \psi \mright) \cdot \oZ \mleft( s, W_{ f'_{ (t) } }, \phi \mright)
\end{equation}
is holomorphic on the half-plane $ \displaystyle \Re(t) > - \frac{1}{2} \Re(s) - \Re( \chi_{ n + 1 } ) $.

We recall the following elementary lemma, which plays a key role in extending the region of absolute convergence; see \cite[Lemma 5.3]{JLS26}. 

\begin{lem}
    \label{lem-extension-of-convergence}
    Let $ \mu $ be a positive measure on a measurable space $ X $, and let $ a : X \to \BR $ be a measurable function. Consider the integral
    \[
        F(z) := \int_X e^{ za(x) } \od \! \mu(x), \qquad z \in \BC.
    \]
    Let $ J_0 \subseteq J $ be two nonempty open intervals in $ \BR $. Assume that $ F(t) < \infty $ for every $ t \in J_0 $, and that there exists a holomorphic function $ G $ on an open neighborhood of $ J $ in $ \BC $ satisfying $ G(t) = F(t) $ for every $ t \in J_0 $. Then the integral defining $ F(z) $ converges absolutely for every $ z \in \mathcal{H}_J $, defines a holomorphic function on $ \mathcal{H}_J $, and satisfies
    \[
        F(t) = G(t), \qquad t \in J.
    \]
\end{lem}

As in the previous subsection, we first assume that $ s $ is real, all the characters are positive-valued, and the functions $ f' $ and $ \phi $ are non-negative. For each $ g \in G_{ n + 1 }^\sigma $, writing $ z_{ n + 1 } g = bk $ according to the Iwasawa decomposition, we have
\begin{equation}
    \label{target-function-Lambda}
    \Lambda \mleft( s, f'_{ (t) }, \phi \mright)
    = \int_{ G_{ n + 1 }^\sigma } \exp \mleft( t \log | b_{ n + 1, n + 1 } |_E \mright) f'( z_{ n + 1 } g ) \phi( v_{ n + 1 } g ) | g |_F^s \od \! g.
\end{equation}
The measure $ f'( z_{ n + 1 } g ) \phi( v_{ n + 1 } g ) | g |_F^s \od \! g $ is positive. Put
\[
     J_0 = ( C, +\infty ), \quad J = \displaystyle \mleft( -\frac{1}{2} \Re(s) - \Re( \chi_{ n + 1 } ), + \infty \mright),
\]
where $ C $ is sufficiently large for the following conditions to be satisfied:
\begin{enumerate}
    \item Equality \eqref{std-sec-Lambda-Z} holds for $ \Re( t ) > C $;
    \item $ \displaystyle C > -\frac{s}{2} - \Re( \chi_{ n + 1 } ) $.
\end{enumerate}
To summarize, the function \eqref{target-function} is holomorphic on the half-plane $\mathcal{H}_J$ and agrees with the absolutely convergent integral \eqref{target-function-Lambda} for $ t \in J_0 $. Therefore, by Lemma \ref{lem-extension-of-convergence}, the integral \eqref{target-function-Lambda} converges absolutely and defines a holomorphic function on the half-plane $ \mathcal{H}_J $, agreeing with \eqref{target-function} for $t\in J$. 

In the general case, we choose non-negative dominating functions $ (f')_{ \mathrm{abs} } $ and $ \phi_{ \mathrm{abs} } $. Let $ (f')_{ \mathrm{abs}, (t) } $ be the standard section obtained from $ (f')_{ \mathrm{abs} } $ by twisting the last character by $ | \cdot |_E^t $. Then
\[
    \mleft| f'_{ (t) } \mright| \le (f')_{ \mathrm{abs}, ( \Re(t) ) }, \quad
    | \phi | \le \phi_{ \mathrm{abs} }.
\]
It follows that
\[
    \mleft| \Lambda \mleft( s, f'_{ (t) }, \phi \mright) \mright| \le \int_{ G_{ n + 1 }^\sigma } \mleft| f'_{ (t) }( z_{ n + 1 } g ) \phi( v_{ n + 1 } g ) \mright| | g |_F^{ \Re(s) } \od \! g \le \Lambda \mleft( \Re(s), (f')_{ \mathrm{abs}, ( \Re(t) ) }, \phi_{ \mathrm{abs} } \mright),
\]
where the right-hand side converges by the non-negative case established above. Thus the integral defining $ \Lambda \mleft( s, f'_{ (t) }, \phi \mright) $ converges absolutely on the half-plane $ \Re(t) > \displaystyle - \frac{1}{2} \Re(s) - \Re( \chi_{ n + 1 } ) $. Taking $ t = 0 $, we obtain the absolute convergence of $ \Lambda( s, f', \phi ) $. Since $ ( 1 -s, \widetilde{ \chi' } ) \in \Omega^{ n + 1 } $, the same conclusion applies to $ \Lambda \mleft( 1 - s, \widetilde{f'}, \widehat{ \phi } \mright) $. Hence the quotient integrals in
Section \ref{subsec:formal-cpt} are absolutely convergent, and the computation there proves $ ( {\rm FE}'_{ n + 1 } ) $.

Moreover, on every closed vertical strip $ \mathcal{H}_{ [ c, d ] } $ contained in this half-plane,
\[
    \begin{aligned}
        \mleft| f'_{ (t) }( z_{ n + 1 } g ) \mright| = \ & | b_{ n + 1, n + 1 } |_E^{ \Re(t) } \mleft| f'( z_{ n + 1 } g ) \mright| \le \mleft( | b_{ n + 1, n + 1 } |_E^c + | b_{ n + 1, n + 1 } |_E^d \mright) \mleft| f'( z_{ n + 1 } g ) \mright|\\
        \le \ & \mleft| f'_{ (c) }( z_{ n + 1 } g ) \mright| + \mleft| f'_{ (d) }( z_{ n + 1 } g ) \mright|.
    \end{aligned}
\]
Therefore, the integrand defining $ \Lambda \mleft( s, f'_{(t)}, \phi \mright) $ is dominated by the sum of the integrands of the absolute-value integrals associated with $ \Lambda \mleft( s, f'_{ (c) }, \phi \mright) $ and $ \Lambda \mleft( s, f'_{ (d) }, \phi \mright) $. Their convergence follows from the absolute convergence
established above. Hence, by \cite[Lemma 2.3(2)]{JLS26}, $ \Lambda \mleft( s, f'_{ (t) }, \phi \mright) $ is holomorphic on $ \mathcal{H}_J $. Since both sides of \eqref{std-sec-Lambda-Z} are holomorphic on $ \mathcal{H}_J $ and agree for sufficiently large $ \Re(t) $, the identity theorem implies that \eqref{std-sec-Lambda-Z} holds throughout $ \mathcal{H}_J $. Setting $ t = 0 $, we obtain the desired equality. This completes the proof of $ ( {\rm MF}_{ n + 1 } ) $.

\section*{Acknowledgment}

The author would like to express sincere gratitude to his supervisor, Dongwen Liu, for the careful guidance, encouragement and valuable suggestions, particularly for helping shape the framework of this paper and for the insightful discussions on convergence issues.

\section*{Declaration on the use of generative AI}

During the preparation of this manuscript, ChatGPT-6.2 was used to assist with reading and understanding relevant literature, language editing, and checking mathematical computations. The author reviewed the suggestions and takes responsibility for the final content of the paper.

\end{document}